\UseRawInputEncoding
\documentclass[12pt,a4paper]{article}
\usepackage[top=1in,bottom=1in,left=0.75in,right=0.75in]{geometry}
\usepackage{iftex}
\ifPDFTeX
  \usepackage{lmodern}
\fi
\usepackage{amsmath,amssymb,amsthm,mathrsfs}
\usepackage{indentfirst,graphicx,tikz}
\definecolor{figblue}{RGB}{34,87,122}
\definecolor{figred}{RGB}{162,59,50}
\definecolor{figgray}{RGB}{96,102,107}
\definecolor{figfill}{RGB}{228,237,242}
\usepackage[colorlinks=true,linkcolor=blue,citecolor=blue,urlcolor=blue]{hyperref}
\numberwithin{equation}{section}
\theoremstyle{plain}
\newtheorem{theorem}{Theorem}[section]
\newtheorem{lemma}[theorem]{Lemma}
\newtheorem{proposition}[theorem]{Proposition}
\newtheorem{corollary}[theorem]{Corollary}
\theoremstyle{definition}

\theoremstyle{remark}
\newtheorem{remark}[theorem]{Remark}
\newcommand{\R}{\mathbb R}

\newcommand{\Div}{\operatorname{div}}

\newcommand{\ds}{\,\mathrm{d}s}

\newcommand{\eps}{\varepsilon}
\newcommand{\dd}{\,\mathrm d}
\newcommand{\dist}{\operatorname{dist}}
\newcommand{\diag}{\operatorname{diag}}
\newcommand{\sph}{\mathbb S^{n-1}}
\newcommand{\G}{\mathcal G}
\colorlet{ink}{figblue}
\colorlet{sea}{figred}
\newcommand{\T}{\mathbb T}
\newcommand{\Z}{\mathbb Z}
\newcommand{\bn}{\boldsymbol n}
\newcommand{\bt}{\boldsymbol t}
\title{Interior and boundary hot spots\\in dimensions two and higher}
\author{Guowei Dai\thanks{School of Mathematical Sciences, Dalian University of Technology,
Dalian, P.R. China.\newline
\mbox{Email: \href{mailto:daiguowei@dlut.edu.cn}{daiguowei@dlut.edu.cn}.}}
\and Yingxin Sun\thanks{School of Mathematical Sciences, Dalian University of Technology,
Dalian, P.R. China.\newline
\mbox{Email: \href{mailto:sunyingxin2023@mail.dlut.edu.cn}{sunyingxin2023@mail.dlut.edu.cn}.}}
\and Yong Zhang\thanks{School of Mathematical Sciences, Jiangsu University,
Zhenjiang, P.R. China.\newline
\mbox{Email: \href{mailto:18842629891@163.com}{18842629891@163.com}.}}}
\date{}

\theoremstyle{plain}
\newtheorem*{proposition*}{Proposition}
\theoremstyle{definition}
\newtheorem{example}[theorem]{Example}
\newtheorem*{remark*}{Remark}
\hypersetup{pdftitle={Interior and boundary hot spots in dimensions two and higher},
            pdfauthor={Guowei Dai, Yingxin Sun, Yong Zhang}}
\begin{document}
\maketitle
\vspace{-2em}

\begin{abstract}
For every \(n\ge 2\), we construct a bounded domain in \(\mathbb{R}^n\) with real-analytic boundary whose first positive Neumann eigenfunction has exactly two interior critical points, namely its unique global maximum and its unique global minimum. Both critical points are nondegenerate, and the ratio of the second positive eigenvalue to the first can be made arbitrarily large. The domains are thin tubes about a closed curve; in the plane, they have one hole. A fourth-order expansion on the two extremal cross-sections determines the difference between the interior and boundary extrema. Cutting the tube along these sections places both extrema on the boundary and preserves the first positive eigenvalue. For \(n\ge 3\), we also construct strictly star-shaped analytic domains with an arbitrarily large eigenvalue ratio and a unique nondegenerate maximum at the center. Finally, we give a criterion excluding interior critical points for a group of low Neumann modes on thin domains with moving Lipschitz cross-sections. We apply it to tubes and layers and obtain a related stability result near a ball.
\par\medskip
\noindent\textbf{Keywords}\quad Neumann eigenfunctions, hot spots, critical points, thin domains
\par\medskip
\noindent\textbf{MSC (2020)}\quad Primary 35P05, 35B38\quad Secondary 35J25, 35B25, 35P15
\end{abstract}

\section{Introduction}\label{sec:results}

Where does the slowest nonconstant mode of the heat equation with
insulated boundary attain its extreme values? Rauch's hot spots
problem \cite{Rauch} asks whether these values occur on the boundary.
Throughout this paper $G$ is a bounded connected domain. Unless stated
otherwise the boundary is Lipschitz. We write
\[
 0=\mu_0(G)<\mu_1(G)\le\mu_2(G)\le\cdots
\]
for the Neumann eigenvalues, repeated according to multiplicity, and
$V_1(G)$ for the real eigenspace of $\mu_1(G)$. Thus
\[
 \int_G\nabla u\cdot\nabla\psi=\mu_1(G)\int_Gu\psi
 \qquad(\psi\in H^1(G)),\quad u\in V_1(G).
\]
We use continuous representatives on $\overline G$. On smooth domains
a boundary critical point means a point where the full gradient is zero.
By the Neumann condition this is equivalent to criticality of the trace.
On the lateral boundary of a tube with Lipschitz cross-sections we
use only base derivatives. We consider two properties, each required for
every $0\ne u\in V_1(G)$.
\begin{align}
 &\nabla u(X)\ne0 \quad(X\in G),\tag{NC}\label{nc}\\
 &\min_{\partial G}u<u(X)<\max_{\partial G}u
                      \quad(X\in G).\tag{SH}\label{sh}
\end{align}
The first implies the second and also rules out saddles and nonglobal
local extrema.

In the plane, Burdzy and Werner \cite{BW} and Burdzy \cite{Bur}
constructed counterexamples on domains with holes. Recent work gives
\eqref{nc} on smooth simply connected planar domains \cite{OAI} and
on simply connected planar Lipschitz domains \cite{DJYZ}.
Li \cite{Li} treats the larger class of simply connected planar
H\"older domains, using the conformal boundary. For a different
approach to \eqref{sh} on simply connected planar Lipschitz domains
see \cite{Ban}. In higher dimensions, Kennedy and Rohleder \cite{KR}
proved positive results for classes of lip domains and symmetric domains.
De Dios Pont \cite{Dio} constructed convex counterexamples in sufficiently
large dimensions. De Dios Pont, Hsu and Taylor \cite{DHT} obtained
sharp bounds for the hot spots ratio over connected Lipschitz domains.

\subsection{Interior extrema with an arbitrarily large eigenvalue ratio}

Can a first positive Neumann eigenfunction have both its maximum and
its minimum strictly inside a domain when $\mu_2/\mu_1$ is arbitrarily
large? Can an interior maximum persist under the same spectral
requirement on a domain diffeomorphic to a ball? We answer the first
question in every dimension $n\ge2$ and the second in every dimension
$n\ge3$. The two constructions have different topology and different
symmetries of the first mode.

\begin{theorem}[Interior hot spots]\label{thm:neg}
Let $K>1$. In each of the following cases there is a bounded centrally
symmetric domain $G\subset\R^n$ with real analytic boundary for which
\begin{equation}\label{eq:gap}
 \mu_2(G)>K\mu_1(G).
\end{equation}
In particular $\mu_1(G)$ is simple.
\begin{enumerate}
\item[\textup{(i)}] \textbf{Closed tubes, $n\ge2$.}
The domain $G$ is diffeomorphic to $\mathbb S^1\times B^{n-1}$,
where $B^{n-1}$ is the open unit ball. Every $0\ne u\in V_1(G)$
is odd under $X\mapsto-X$ and has precisely two critical points in
$G$. They are the unique global maximum $p_+$ and minimum $p_-=-p_+$
on $\overline G$, and
\begin{equation}\label{eq:ext}
 \begin{gathered}
 D^2u(p_+)<0,\qquad D^2u(p_-)>0,\\
 u(p_-)<\min_{\partial G}u<\max_{\partial G}u<u(p_+).
 \end{gathered}
\end{equation}
For $n=2$, $\partial G$ consists of two disjoint real analytic Jordan
curves and $G$ has exactly one hole.
\item[\textup{(ii)}] \textbf{Strictly star-shaped domains, $n\ge3$.}
The domain $G$ contains the origin, is invariant under signed coordinate
permutations and satisfies $X\cdot\nu(X)>0$ on $\partial G$.
After a choice of sign, a first positive eigenfunction satisfies
\begin{equation}\label{eq:strictgap}
 u(0)>u(X)\quad(X\in\overline G\setminus\{0\}),\qquad
 D^2u(0)=-\frac{\mu_1(G)u(0)}n I_n<0.
\end{equation}
The closure of $G$ is smoothly diffeomorphic to the closed ball.
\end{enumerate}
\end{theorem}

The domain in part~\textup{(i)} avoids the origin. Its two extrema
are interchanged by central inversion. In part~\textup{(ii)} the
eigenfunction is even under this inversion. Its minimum cannot be
unique, since a unique minimizer would have to be the origin as well.
The restriction on dimension in part~\textup{(ii)} agrees with the
planar simply connected results cited above.

There is a direct way to change the location of the extrema in
part~\textup{(i)} while retaining the spectral inequality.
\begin{corollary}[Cutting a closed tube]\label{cor:cut}
The domain in Theorem~\ref{thm:neg}\textup{(i)} can be chosen so
that $G^+=G\cap\{X_1>0\}$ is a connected Lipschitz domain with
\begin{equation}\label{eq:cut}
 \mu_1(G^+)=\mu_1(G),\qquad \mu_2(G^+)\ge\mu_2(G).
\end{equation}
The restriction of $u$ spans $V_1(G^+)$. It has no interior critical
point in $G^+$. Its two unique extrema lie in the relative interiors
of the two new caps, one on each cap. Thus both \eqref{nc} and
\eqref{sh} hold on $G^+$.
\end{corollary}

\subsection{Two constructions}
Burdzy's one-hole example \cite[Theorem~1.1]{Bur} gives both strict
inequalities between the interior and boundary extrema on a planar
domain with piecewise smooth boundary. In our family the two passages
between the upper and lower parts of the tube control the ratio
\eqref{eq:gap}. The transverse radius is chosen so that the limiting
weighted equation on the circle is the same in every dimension.
The eigenvalue ratio and the ratio of the interior maximum to the
boundary maximum measure different effects. For a fixed passage
parameter the latter ratio tends to one as the tube collapses.

The critical sections of the limiting eigenfunction require finer
information. Quadratic corrections on collapsing fibers occur, for
example, in Lu and Rowlett \cite[Section~5]{LR}. In our geometry
this correction vanishes on each extremal section. By projecting
the equation onto functions of zero sectional mean we obtain a
quartic profile proportional to $|z|^4-2|z|^2$ on the transverse
unit ball. Its radial derivative and the exact Neumann condition
exclude other interior critical points, even near the lateral boundary.
The interval $-1<z<1$ gives the planar case.

For part~\textup{(ii)} we start from the angular construction of Atar
and Burdzy \cite{AB}, who obtained a three-dimensional star-shaped
Lipschitz domain with a unique maximum at the origin. A Poincar\'e
inequality on the retained directions separates the first two positive
eigenvalues in every dimension $n\ge3$. With outer radius $R$ the
estimates are $\mu_1\le C_nR^{-n}$ and $\mu_2\ge c_nR^{-2}$.
The error of a radial trial function is a trace functional on the unit
sphere. Its decay as the angular mesh tends to zero allows us to
locate the maximum and then preserve it when making the boundary
strictly star-shaped and real analytic.

\subsection{Boundary hot spots under dimension reduction}
Corollary~\ref{cor:cut} uses the exact reflection symmetry of a
particular tube. To treat tubes with no such symmetry, we allow
the sections to move and deform, and require a product structure
near each end. For such a thin domain, the volume of the
section determines a weighted Neumann problem on the base. We ask when
the location of critical points passes from this problem to the original
domain. Convergence of the eigenfunctions in energy gives little
information near the ends of a tube, where the derivative of the
limiting mode vanishes. We obtain uniform estimates through order two
in the base directions, including at the boundary of a Lipschitz section.

The following result illustrates the conclusion. We write $E(s)$ for
the matrix with columns given by an orthonormal frame in the normal
space to a curve.

\begin{theorem}[Moving cross-sections]\label{thm:tubeintro}
Let $F\subset\R^{n-1}$ be a bounded connected Lipschitz domain.
Let $\gamma:[0,L]\to\R^n$ be a smooth embedded unit-speed arc,
straight near its ends, with a smooth orthonormal normal frame $E(s)$
constant near the ends. Let $T_s$ be a smooth family of ambient
diffeomorphisms on a neighborhood of $\overline F$, independent of $s$
near each end. Set
\[
 \Psi_\eps(s,y)=\gamma(s)+\eps E(s)T_s(y),\qquad
 G_\eps=\Psi_\eps((0,L)\times F).
\]
For all sufficiently small $\eps>0$, $\mu_1(G_\eps)$ is simple. After a
choice of sign and the normalization
$\int_{G_\eps}u_\eps^2=\eps^{n-1}$, its eigenfunction satisfies
\begin{equation}\label{tubeineq}
 -\partial_s(u_\eps\circ\Psi_\eps)(s,y)
 \ge c\min\{s,L-s\},\qquad (s,y)\in(0,L)\times\overline F,
\end{equation}
where $c>0$ is independent of $\eps$. In particular \eqref{nc} and
\eqref{sh} hold. All maxima are on the initial cap and all minima on
the terminal cap.
\end{theorem}

Krej\v{c}i\v{r}\'ik and Tu\v{s}ek \cite{KT} studied the location of
extrema in thin curved strips about curves on surfaces. In Theorem~\ref{thm:tubeintro} the
cross-section may be any bounded connected Lipschitz domain, and its
shape and volume may vary. The half-tubes of Corollary~\ref{cor:cut}
need not have a product collar, so their conclusion uses a separate
argument. For a base $B$ of dimension $k$ the limiting problem is
\[
 -\Div(a\nabla v)=\lambda a v,\qquad \partial_\nu v=0,
 \qquad a(x)=|T_x(F)|.
\]
Let $E_*$ be its first positive eigenspace, of dimension $d$.
Theorem~\ref{thm:transfer} gives a uniform lower bound for the
base gradient on the span of the first $d$ positive modes if each
$0\ne v\in E_*$ has no critical point in $B$ and satisfies
\[
 D^2v(b)[\nu(b),\nu(b)]\ne0
 \quad\text{whenever }b\in\partial B,\quad\nabla v(b)=0.
\]
The bound is proportional to the distance from the boundary of the
base. It persists when the multiple eigenvalue splits.

A related argument gives a full-dimensional stability result.
For $G$ sufficiently close to the unit ball in $C^{2,\alpha}$, every
nonzero linear combination of its first $n$ positive modes has just
two critical points on $\overline G$, a maximum and a minimum on the
boundary (Theorem~\ref{thm:ball}). The map formed by these $n$
modes gives a diffeomorphism onto a strictly convex domain. Its
Jacobian vanishes to first order at the boundary
(Corollary~\ref{cor:coordinates}).

\subsection{Organization}
Section~\ref{sec:geom} constructs the closed tubes and separates the
two lowest positive eigenvalues. Section~\ref{sec:profile} proves
Theorem~\ref{thm:neg}\textup{(i)} and Corollary~\ref{cor:cut}.
Sections~\ref{sec:grid} and~\ref{sec:negative} prove
Theorem~\ref{thm:neg}\textup{(ii)}. Sections~\ref{sec:transfer}
and~\ref{sec:reg} establish the estimates for thin domains with
boundary on the base. Section~\ref{sec:apps} treats tubes, layers
and perturbations of a ball. Section~\ref{sec:prod} describes the
first eigenspace of a product and the effect of a transverse
deformation on the maximum. Appendix~\ref{app:kernel} gives an
obstruction to extending a planar boundary multiplier to $n\ge3$.

\section{Closed tubes and their weighted spectrum}\label{sec:geom}
\subsection{The center curve and the cross-sections}
Let $m=n-1\ge1$, let $B^m$ be the unit ball in $\R^m$ and put
$\omega_m=|B^m|$. We construct a tube in $\R^n$ around a curve in the
first two coordinate directions. The case $m=1$ gives a planar domain with one hole.
Set $\T=\R/(2\pi\Z)$ and $L=\pi/2$. Define
\begin{align}
 \theta(s)&=s-\tfrac12\sin(2s),&
 \kappa(s)&=\theta'(s)=2\sin^2s,\label{eq:turning}\\
 \bt(s)&=(\cos\theta(s),-\sin\theta(s)),&
 \bn(s)&=(\sin\theta(s),\cos\theta(s)),\notag\\
 \gamma(s)&=\left(\int_0^s\cos\theta(t)\dd t,\
                    \int_s^L\sin\theta(t)\dd t\right).\label{eq:gamma}
\end{align}
Thus $\gamma'=\bt$, $\bt'=-\kappa\bn$ and $\bn'=\kappa\bt$.
Write $R_x(x,y)=(-x,y)$ and $R_y(x,y)=(x,-y)$. The identities
$\theta(-s)=-\theta(s)$ and $\theta(\pi-s)=\pi-\theta(s)$ give
\[
 \gamma(-s)=R_x\gamma(s),\qquad
 \gamma(\pi-s)=R_y\gamma(s),\qquad
 \gamma(s+\pi)=-\gamma(s).
\]
The same formulas hold for $\bn$. On $0<s<L$ one has
$0<\theta(s)<\pi/2$. The first quadrant arc has strictly increasing
first coordinate and strictly decreasing second coordinate.
Its reflections form a simple closed real analytic curve.
We regard $\gamma,\bt,\bn$ as vectors in $\R^n$ by appending zeros.
Define $E(s):\R^m\to\R^n$ to have the orthonormal columns
$\bn(s),e_3,\ldots,e_n$. Write $z=(z_1,z')$ in this frame, with the
last block absent for $m=1$. For $0<\delta<\pi/4$ put
\begin{equation}\label{eq:width}
 a(s)=a_\delta(s)=\delta^2+\cos^2s\,(1+2\sin^2s),\qquad
 h(s)=a(s)^{1/m},\qquad H=h(0).
\end{equation}
The function $h$ is positive, real analytic, even and $\pi$-periodic.
We have
\begin{equation}\label{eq:jets}
 a(\pm L)=\delta^2,\qquad h'(0)=0,\qquad
 h''(0)=\frac{2}{mH^{m-1}}>0,\qquad \kappa(0)=\kappa'(0)=0.
\end{equation}
The small values of $a$ at $\pm L$ produce two narrow passages.
The sign of $h''(0)$ and the vanishing curvature at zero determine
the transverse profile at the maximum.

On $Q=\T\times B^m$ set
\begin{equation}\label{eq:F}
 \begin{aligned}
 F_\eps(s,z)&=\gamma(s)+\eps h(s)E(s)z,\qquad
 \Omega_{\delta,\eps}=F_\eps(Q),\\
 J(s,z)&=1+\eps\kappa(s)h(s)z_1 .
 \end{aligned}
\end{equation}
For fixed $\delta$ and sufficiently small $\eps>0$ the normal tubular
neighborhood theorem gives an embedding of $\overline Q$ whose image
avoids the origin. Indeed,
\[
 (F_\eps)_s=J\bt+\eps h'Ez,\quad
 D_z F_\eps=\eps hE,\quad
 |\det DF_\eps|=\eps^m aJ,\quad \tfrac12\le J\le\tfrac32 .
\]
The boundary is the analytic image of $\T\times\partial B^m$ under
this embedding. When $m=1$ these are two disjoint Jordan curves,
both isotopic to $\gamma$ in a neighborhood avoiding the origin.
The section at $s$ has $m$-dimensional volume $\omega_m\eps^m a(s)$.
This choice isolates the dependence on dimension in the transverse
calculation.

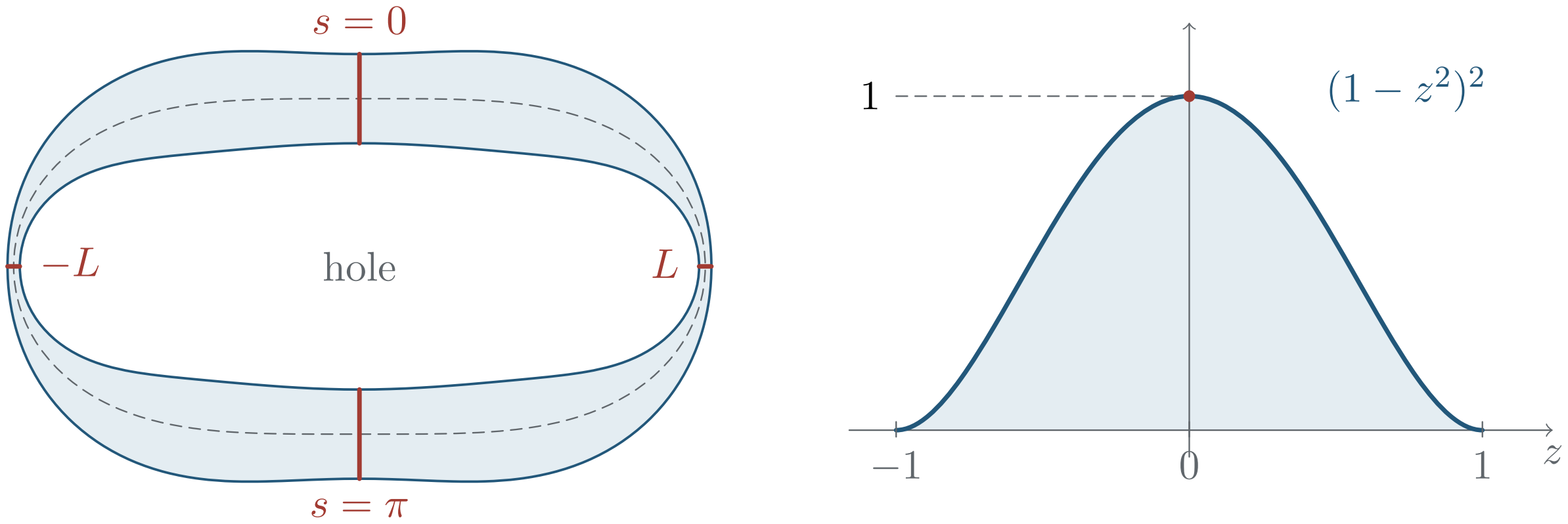
\begin{figure}[!htb]
\centering
\resizebox{.93\linewidth}{!}{%
\begin{tikzpicture}[font=\small,line cap=round,line join=round]
\begin{scope}[x=2.55cm,y=2.55cm]
\path[fill=figfill,draw=figblue,even odd rule,line width=.65pt]
(0.00000,0.77288)
 .. controls (0.03740,0.77288) and (0.07480,0.77349) .. (0.11235,0.77456)
 .. controls (0.14991,0.77563) and (0.18762,0.77716) .. (0.22566,0.77870)
 .. controls (0.26369,0.78024) and (0.30206,0.78178) .. (0.34092,0.78266)
 .. controls (0.37977,0.78353) and (0.41913,0.78373) .. (0.45904,0.78243)
 .. controls (0.49894,0.78113) and (0.53942,0.77832) .. (0.58030,0.77316)
 .. controls (0.62119,0.76800) and (0.66248,0.76046) .. (0.70370,0.74983)
 .. controls (0.74492,0.73921) and (0.78606,0.72547) .. (0.82631,0.70821)
 .. controls (0.86655,0.69094) and (0.90587,0.67014) .. (0.94324,0.64585)
 .. controls (0.98061,0.62156) and (1.01600,0.59378) .. (1.04843,0.56309)
 .. controls (1.08085,0.53239) and (1.11030,0.49880) .. (1.13614,0.46327)
 .. controls (1.16198,0.42774) and (1.18421,0.39030) .. (1.20273,0.35199)
 .. controls (1.22125,0.31368) and (1.23609,0.27451) .. (1.24760,0.23525)
 .. controls (1.25911,0.19598) and (1.26733,0.15661) .. (1.27271,0.11739)
 .. controls (1.27810,0.07817) and (1.28069,0.03908) .. (1.28069,0.00000)
 .. controls (1.28069,-0.03908) and (1.27810,-0.07817) .. (1.27271,-0.11739)
 .. controls (1.26733,-0.15661) and (1.25911,-0.19598) .. (1.24760,-0.23525)
 .. controls (1.23609,-0.27451) and (1.22125,-0.31368) .. (1.20273,-0.35199)
 .. controls (1.18421,-0.39030) and (1.16198,-0.42774) .. (1.13614,-0.46327)
 .. controls (1.11030,-0.49880) and (1.08085,-0.53239) .. (1.04843,-0.56309)
 .. controls (1.01600,-0.59378) and (0.98061,-0.62156) .. (0.94324,-0.64585)
 .. controls (0.90587,-0.67014) and (0.86655,-0.69094) .. (0.82631,-0.70821)
 .. controls (0.78606,-0.72547) and (0.74492,-0.73921) .. (0.70370,-0.74983)
 .. controls (0.66248,-0.76046) and (0.62119,-0.76800) .. (0.58030,-0.77316)
 .. controls (0.53942,-0.77832) and (0.49894,-0.78113) .. (0.45904,-0.78243)
 .. controls (0.41913,-0.78373) and (0.37977,-0.78353) .. (0.34092,-0.78266)
 .. controls (0.30206,-0.78178) and (0.26369,-0.78024) .. (0.22566,-0.77870)
 .. controls (0.18762,-0.77716) and (0.14991,-0.77563) .. (0.11235,-0.77456)
 .. controls (0.07480,-0.77349) and (0.03740,-0.77288) .. (0.00000,-0.77288)
 .. controls (-0.03740,-0.77288) and (-0.07480,-0.77349) .. (-0.11235,-0.77456)
 .. controls (-0.14991,-0.77563) and (-0.18762,-0.77716) .. (-0.22566,-0.77870)
 .. controls (-0.26369,-0.78024) and (-0.30206,-0.78178) .. (-0.34092,-0.78266)
 .. controls (-0.37977,-0.78353) and (-0.41913,-0.78373) .. (-0.45904,-0.78243)
 .. controls (-0.49894,-0.78113) and (-0.53942,-0.77832) .. (-0.58030,-0.77316)
 .. controls (-0.62119,-0.76800) and (-0.66248,-0.76046) .. (-0.70370,-0.74983)
 .. controls (-0.74492,-0.73921) and (-0.78606,-0.72547) .. (-0.82631,-0.70821)
 .. controls (-0.86655,-0.69094) and (-0.90587,-0.67014) .. (-0.94324,-0.64585)
 .. controls (-0.98061,-0.62156) and (-1.01600,-0.59378) .. (-1.04843,-0.56309)
 .. controls (-1.08085,-0.53239) and (-1.11030,-0.49880) .. (-1.13614,-0.46327)
 .. controls (-1.16198,-0.42774) and (-1.18421,-0.39030) .. (-1.20273,-0.35199)
 .. controls (-1.22125,-0.31368) and (-1.23609,-0.27451) .. (-1.24760,-0.23525)
 .. controls (-1.25911,-0.19598) and (-1.26733,-0.15661) .. (-1.27271,-0.11739)
 .. controls (-1.27810,-0.07817) and (-1.28069,-0.03908) .. (-1.28069,-0.00000)
 .. controls (-1.28069,0.03908) and (-1.27810,0.07817) .. (-1.27271,0.11739)
 .. controls (-1.26733,0.15661) and (-1.25911,0.19598) .. (-1.24760,0.23525)
 .. controls (-1.23609,0.27451) and (-1.22125,0.31368) .. (-1.20273,0.35199)
 .. controls (-1.18421,0.39030) and (-1.16198,0.42774) .. (-1.13614,0.46327)
 .. controls (-1.11030,0.49880) and (-1.08085,0.53239) .. (-1.04843,0.56309)
 .. controls (-1.01600,0.59378) and (-0.98061,0.62156) .. (-0.94324,0.64585)
 .. controls (-0.90587,0.67014) and (-0.86655,0.69094) .. (-0.82631,0.70821)
 .. controls (-0.78606,0.72547) and (-0.74492,0.73921) .. (-0.70370,0.74983)
 .. controls (-0.66248,0.76046) and (-0.62119,0.76800) .. (-0.58030,0.77316)
 .. controls (-0.53942,0.77832) and (-0.49894,0.78113) .. (-0.45904,0.78243)
 .. controls (-0.41913,0.78373) and (-0.37977,0.78353) .. (-0.34092,0.78266)
 .. controls (-0.30206,0.78178) and (-0.26369,0.78024) .. (-0.22566,0.77870)
 .. controls (-0.18762,0.77716) and (-0.14991,0.77563) .. (-0.11235,0.77456)
 .. controls (-0.07480,0.77349) and (-0.03740,0.77288) .. (-0.00000,0.77288) -- cycle
(0.00000,0.44808)
 .. controls (0.03740,0.44808) and (0.07480,0.44748) .. (0.11205,0.44634)
 .. controls (0.14929,0.44520) and (0.18638,0.44351) .. (0.22314,0.44142)
 .. controls (0.25990,0.43932) and (0.29633,0.43682) .. (0.33225,0.43409)
 .. controls (0.36817,0.43135) and (0.40358,0.42839) .. (0.43834,0.42536)
 .. controls (0.47311,0.42234) and (0.50723,0.41925) .. (0.54069,0.41616)
 .. controls (0.57415,0.41308) and (0.60695,0.41000) .. (0.63925,0.40682)
 .. controls (0.67154,0.40363) and (0.70333,0.40034) .. (0.73486,0.39655)
 .. controls (0.76639,0.39275) and (0.79769,0.38845) .. (0.82892,0.38292)
 .. controls (0.86014,0.37738) and (0.89133,0.37060) .. (0.92230,0.36161)
 .. controls (0.95327,0.35261) and (0.98405,0.34138) .. (1.01390,0.32697)
 .. controls (1.04374,0.31256) and (1.07265,0.29494) .. (1.09929,0.27363)
 .. controls (1.12594,0.25231) and (1.15029,0.22729) .. (1.17073,0.19893)
 .. controls (1.19117,0.17057) and (1.20766,0.13886) .. (1.21884,0.10514)
 .. controls (1.23003,0.07143) and (1.23589,0.03572) .. (1.23589,-0.00000)
 .. controls (1.23589,-0.03572) and (1.23003,-0.07143) .. (1.21884,-0.10514)
 .. controls (1.20766,-0.13886) and (1.19117,-0.17057) .. (1.17073,-0.19893)
 .. controls (1.15029,-0.22729) and (1.12594,-0.25231) .. (1.09929,-0.27363)
 .. controls (1.07265,-0.29494) and (1.04374,-0.31256) .. (1.01390,-0.32697)
 .. controls (0.98405,-0.34138) and (0.95327,-0.35261) .. (0.92230,-0.36161)
 .. controls (0.89133,-0.37060) and (0.86014,-0.37738) .. (0.82892,-0.38292)
 .. controls (0.79769,-0.38845) and (0.76639,-0.39275) .. (0.73486,-0.39655)
 .. controls (0.70333,-0.40034) and (0.67154,-0.40363) .. (0.63925,-0.40682)
 .. controls (0.60695,-0.41000) and (0.57415,-0.41308) .. (0.54069,-0.41616)
 .. controls (0.50723,-0.41925) and (0.47311,-0.42234) .. (0.43834,-0.42536)
 .. controls (0.40358,-0.42839) and (0.36817,-0.43135) .. (0.33225,-0.43409)
 .. controls (0.29633,-0.43682) and (0.25990,-0.43932) .. (0.22314,-0.44142)
 .. controls (0.18638,-0.44351) and (0.14929,-0.44520) .. (0.11205,-0.44634)
 .. controls (0.07480,-0.44748) and (0.03740,-0.44808) .. (0.00000,-0.44808)
 .. controls (-0.03740,-0.44808) and (-0.07480,-0.44748) .. (-0.11205,-0.44634)
 .. controls (-0.14929,-0.44520) and (-0.18638,-0.44351) .. (-0.22314,-0.44142)
 .. controls (-0.25990,-0.43932) and (-0.29633,-0.43682) .. (-0.33225,-0.43409)
 .. controls (-0.36817,-0.43135) and (-0.40358,-0.42839) .. (-0.43834,-0.42536)
 .. controls (-0.47311,-0.42234) and (-0.50723,-0.41925) .. (-0.54069,-0.41616)
 .. controls (-0.57415,-0.41308) and (-0.60695,-0.41000) .. (-0.63925,-0.40682)
 .. controls (-0.67154,-0.40363) and (-0.70333,-0.40034) .. (-0.73486,-0.39655)
 .. controls (-0.76639,-0.39275) and (-0.79769,-0.38845) .. (-0.82892,-0.38292)
 .. controls (-0.86014,-0.37738) and (-0.89133,-0.37060) .. (-0.92230,-0.36161)
 .. controls (-0.95327,-0.35261) and (-0.98405,-0.34138) .. (-1.01390,-0.32697)
 .. controls (-1.04374,-0.31256) and (-1.07265,-0.29494) .. (-1.09929,-0.27363)
 .. controls (-1.12594,-0.25231) and (-1.15029,-0.22729) .. (-1.17073,-0.19893)
 .. controls (-1.19117,-0.17057) and (-1.20766,-0.13886) .. (-1.21884,-0.10514)
 .. controls (-1.23003,-0.07143) and (-1.23589,-0.03572) .. (-1.23589,-0.00000)
 .. controls (-1.23589,0.03572) and (-1.23003,0.07143) .. (-1.21884,0.10514)
 .. controls (-1.20766,0.13886) and (-1.19117,0.17057) .. (-1.17073,0.19893)
 .. controls (-1.15029,0.22729) and (-1.12594,0.25231) .. (-1.09929,0.27363)
 .. controls (-1.07265,0.29494) and (-1.04374,0.31256) .. (-1.01390,0.32697)
 .. controls (-0.98405,0.34138) and (-0.95327,0.35261) .. (-0.92230,0.36161)
 .. controls (-0.89133,0.37060) and (-0.86014,0.37738) .. (-0.82892,0.38292)
 .. controls (-0.79769,0.38845) and (-0.76639,0.39275) .. (-0.73486,0.39655)
 .. controls (-0.70333,0.40034) and (-0.67154,0.40363) .. (-0.63925,0.40682)
 .. controls (-0.60695,0.41000) and (-0.57415,0.41308) .. (-0.54069,0.41616)
 .. controls (-0.50723,0.41925) and (-0.47311,0.42234) .. (-0.43834,0.42536)
 .. controls (-0.40358,0.42839) and (-0.36817,0.43135) .. (-0.33225,0.43409)
 .. controls (-0.29633,0.43682) and (-0.25990,0.43932) .. (-0.22314,0.44142)
 .. controls (-0.18638,0.44351) and (-0.14929,0.44520) .. (-0.11205,0.44634)
 .. controls (-0.07480,0.44748) and (-0.03740,0.44808) .. (-0.00000,0.44808) -- cycle
;
\draw[figgray,densely dashed,line width=.4pt] (0.00000,0.61048)
 .. controls (0.05236,0.61048) and (0.10472,0.61051) .. (0.15708,0.61038)
 .. controls (0.20944,0.61024) and (0.26180,0.60994) .. (0.31415,0.60888)
 .. controls (0.36650,0.60782) and (0.41884,0.60599) .. (0.47109,0.60250)
 .. controls (0.52333,0.59901) and (0.57548,0.59384) .. (0.62723,0.58587)
 .. controls (0.67898,0.57790) and (0.73034,0.56712) .. (0.78058,0.55238)
 .. controls (0.83083,0.53764) and (0.87996,0.51891) .. (0.92671,0.49534)
 .. controls (0.97347,0.47177) and (1.01783,0.44333) .. (1.05804,0.40980)
 .. controls (1.09826,0.37626) and (1.13429,0.33763) .. (1.16420,0.29465)
 .. controls (1.19411,0.25168) and (1.21786,0.20437) .. (1.23392,0.15453)
 .. controls (1.24997,0.10469) and (1.25829,0.05236) .. (1.25829,0.00000)
 .. controls (1.25829,-0.05236) and (1.24997,-0.10469) .. (1.23392,-0.15453)
 .. controls (1.21786,-0.20437) and (1.19411,-0.25168) .. (1.16420,-0.29465)
 .. controls (1.13429,-0.33763) and (1.09826,-0.37626) .. (1.05804,-0.40980)
 .. controls (1.01783,-0.44333) and (0.97347,-0.47177) .. (0.92671,-0.49534)
 .. controls (0.87996,-0.51891) and (0.83083,-0.53764) .. (0.78058,-0.55238)
 .. controls (0.73034,-0.56712) and (0.67898,-0.57790) .. (0.62723,-0.58587)
 .. controls (0.57548,-0.59384) and (0.52333,-0.59901) .. (0.47109,-0.60250)
 .. controls (0.41884,-0.60599) and (0.36650,-0.60782) .. (0.31415,-0.60888)
 .. controls (0.26180,-0.60994) and (0.20944,-0.61024) .. (0.15708,-0.61038)
 .. controls (0.10472,-0.61051) and (0.05236,-0.61048) .. (0.00000,-0.61048)
 .. controls (-0.05236,-0.61048) and (-0.10472,-0.61051) .. (-0.15708,-0.61038)
 .. controls (-0.20944,-0.61024) and (-0.26180,-0.60994) .. (-0.31415,-0.60888)
 .. controls (-0.36650,-0.60782) and (-0.41884,-0.60599) .. (-0.47109,-0.60250)
 .. controls (-0.52333,-0.59901) and (-0.57548,-0.59384) .. (-0.62723,-0.58587)
 .. controls (-0.67898,-0.57790) and (-0.73034,-0.56712) .. (-0.78058,-0.55238)
 .. controls (-0.83083,-0.53764) and (-0.87996,-0.51891) .. (-0.92671,-0.49534)
 .. controls (-0.97347,-0.47177) and (-1.01783,-0.44333) .. (-1.05804,-0.40980)
 .. controls (-1.09826,-0.37626) and (-1.13429,-0.33763) .. (-1.16420,-0.29465)
 .. controls (-1.19411,-0.25168) and (-1.21786,-0.20437) .. (-1.23392,-0.15453)
 .. controls (-1.24997,-0.10469) and (-1.25829,-0.05236) .. (-1.25829,-0.00000)
 .. controls (-1.25829,0.05236) and (-1.24997,0.10469) .. (-1.23392,0.15453)
 .. controls (-1.21786,0.20437) and (-1.19411,0.25168) .. (-1.16420,0.29465)
 .. controls (-1.13429,0.33763) and (-1.09826,0.37626) .. (-1.05804,0.40980)
 .. controls (-1.01783,0.44333) and (-0.97347,0.47177) .. (-0.92671,0.49534)
 .. controls (-0.87996,0.51891) and (-0.83083,0.53764) .. (-0.78058,0.55238)
 .. controls (-0.73034,0.56712) and (-0.67898,0.57790) .. (-0.62723,0.58587)
 .. controls (-0.57548,0.59384) and (-0.52333,0.59901) .. (-0.47109,0.60250)
 .. controls (-0.41884,0.60599) and (-0.36650,0.60782) .. (-0.31415,0.60888)
 .. controls (-0.26180,0.60994) and (-0.20944,0.61024) .. (-0.15708,0.61038)
 .. controls (-0.10472,0.61051) and (-0.05236,0.61048) .. (-0.00000,0.61048) -- cycle;
\draw[figred,very thick] (0,.44808)--(0,.77288) (0,-.44808)--(0,-.77288);
\draw[figred,very thick] (1.23589,0)--(1.28069,0) (-1.23589,0)--(-1.28069,0);
\node[figgray] at (0,0) {hole};
\node[above,figred] at (0,.79) {$s=0$};
\node[below,figred] at (0,-.79) {$s=\pi$};
\node[figred,anchor=east] at (1.22,.01) {$L$};
\node[figred,anchor=west] at (-1.22,.01) {$-L$};
\end{scope}
\begin{scope}[shift={(7.7cm,-1.52cm)},x=2.72cm,y=3.10cm]
\path[fill=figfill]
(-1.00000,0.00000)
 .. controls (-0.96296,0.00000) and (-0.92593,0.01641) .. (-0.88889,0.04405)
 .. controls (-0.85185,0.07169) and (-0.81481,0.11055) .. (-0.77778,0.15607)
 .. controls (-0.74074,0.20160) and (-0.70370,0.25377) .. (-0.66667,0.30864)
 .. controls (-0.62963,0.36351) and (-0.59259,0.42107) .. (-0.55556,0.47798)
 .. controls (-0.51852,0.53488) and (-0.48148,0.59112) .. (-0.44444,0.64396)
 .. controls (-0.40741,0.69679) and (-0.37037,0.74623) .. (-0.33333,0.79012)
 .. controls (-0.29630,0.83402) and (-0.25926,0.87238) .. (-0.22222,0.90367)
 .. controls (-0.18519,0.93497) and (-0.14815,0.95920) .. (-0.11111,0.97546)
 .. controls (-0.07407,0.99172) and (-0.03704,1.00000) .. (0.00000,1.00000)
 .. controls (0.03704,1.00000) and (0.07407,0.99172) .. (0.11111,0.97546)
 .. controls (0.14815,0.95920) and (0.18519,0.93497) .. (0.22222,0.90367)
 .. controls (0.25926,0.87238) and (0.29630,0.83402) .. (0.33333,0.79012)
 .. controls (0.37037,0.74623) and (0.40741,0.69679) .. (0.44444,0.64396)
 .. controls (0.48148,0.59112) and (0.51852,0.53488) .. (0.55556,0.47798)
 .. controls (0.59259,0.42107) and (0.62963,0.36351) .. (0.66667,0.30864)
 .. controls (0.70370,0.25377) and (0.74074,0.20160) .. (0.77778,0.15607)
 .. controls (0.81481,0.11055) and (0.85185,0.07169) .. (0.88889,0.04405)
 .. controls (0.92593,0.01641) and (0.96296,0.00000) .. (1.00000,0.00000) -- cycle;
\draw[figgray,->] (-1.16,0)--(1.24,0) node[below] {$z$};
\draw[figgray,->] (0,-.08)--(0,1.22);
\draw[figgray,densely dashed] (-1,1)--(0,1);
\draw[figblue,very thick] (-1.00000,0.00000)
 .. controls (-0.96296,0.00000) and (-0.92593,0.01641) .. (-0.88889,0.04405)
 .. controls (-0.85185,0.07169) and (-0.81481,0.11055) .. (-0.77778,0.15607)
 .. controls (-0.74074,0.20160) and (-0.70370,0.25377) .. (-0.66667,0.30864)
 .. controls (-0.62963,0.36351) and (-0.59259,0.42107) .. (-0.55556,0.47798)
 .. controls (-0.51852,0.53488) and (-0.48148,0.59112) .. (-0.44444,0.64396)
 .. controls (-0.40741,0.69679) and (-0.37037,0.74623) .. (-0.33333,0.79012)
 .. controls (-0.29630,0.83402) and (-0.25926,0.87238) .. (-0.22222,0.90367)
 .. controls (-0.18519,0.93497) and (-0.14815,0.95920) .. (-0.11111,0.97546)
 .. controls (-0.07407,0.99172) and (-0.03704,1.00000) .. (0.00000,1.00000)
 .. controls (0.03704,1.00000) and (0.07407,0.99172) .. (0.11111,0.97546)
 .. controls (0.14815,0.95920) and (0.18519,0.93497) .. (0.22222,0.90367)
 .. controls (0.25926,0.87238) and (0.29630,0.83402) .. (0.33333,0.79012)
 .. controls (0.37037,0.74623) and (0.40741,0.69679) .. (0.44444,0.64396)
 .. controls (0.48148,0.59112) and (0.51852,0.53488) .. (0.55556,0.47798)
 .. controls (0.59259,0.42107) and (0.62963,0.36351) .. (0.66667,0.30864)
 .. controls (0.70370,0.25377) and (0.74074,0.20160) .. (0.77778,0.15607)
 .. controls (0.81481,0.11055) and (0.85185,0.07169) .. (0.88889,0.04405)
 .. controls (0.92593,0.01641) and (0.96296,0.00000) .. (1.00000,0.00000) ;
\foreach \t in {-1,0,1}{\draw[figgray] (\t,.025)--(\t,-.02) node[below] {$\t$};}
\fill[figred] (0,1) circle (1.55pt);
\node[left] at (-1,1) {$1$};
\node[figblue] at (.74,1.02) {$(1-z^2)^2$};
\end{scope}
\end{tikzpicture}
}
\caption{Left, a planar tube from \eqref{eq:F} with $\delta=0.4$ and
$\eps=0.14$ for visibility. The dashed curve is $\gamma$. The sections
$s=0,\pi$ become the two caps in Corollary~\ref{cor:cut}. Right, the
limiting excess above the endpoint value on the upper section in
Theorem~\ref{thm:profile}, divided by $A\eps^4/12$. In dimension $n$,
division by $A\eps^4/[4(n+1)]$ gives the same profile on each diameter.}
\label{fig:geometry}
\end{figure}

\subsection{Separation of the weighted eigenvalues}
Denote the eigenvalues of
\begin{equation}\label{eq:periodic}
 -(av')'=\lambda av\quad\text{on }\T
\end{equation}
by $0=\lambda_0<\lambda_1\le\lambda_2\le\cdots$, with multiplicity.
Its Rayleigh quotient on $H^1(\T)$ is
$\mathcal R(f)=\int_\T a|f'|^2\ds/\int_\T a|f|^2\ds$.

\begin{lemma}\label{lem:sep}
For $0<\delta<1/(24\pi)$ one has
\begin{equation}\label{eq:sep}
 \lambda_1\le\frac{16}{\pi}\delta,\qquad
 \lambda_2\ge c_0:=\frac{8}{3\pi^2}.
\end{equation}
The eigenvalue $\lambda=\lambda_1$ is simple. Choose its eigenfunction
$v$ with $\omega_m\int_\T av^2\ds=1$ and $v(0)>0$. Then
\begin{align}
 v(-s)&=v(s),& v(\pi-s)&=-v(s),& v(s+\pi)&=-v(s),\label{eq:vsyms}\\
 v'(s)&<0\quad(0<s<\pi),&&& v''(0)&=-\lambda v(0)<0.\label{eq:vmon}
\end{align}
\end{lemma}
\begin{proof}
Consider the first Dirichlet eigenvalue $\lambda_D$ of the same
differential expression on $(-L,L)$. Its positive first eigenfunction is
even by simplicity. Odd reflection at each endpoint gives a periodic
eigenfunction on $\T$ with \eqref{eq:vsyms}. The reflected function
and its flux $av'$ match at the endpoints because $a$ is even about
both of them. Equation \eqref{eq:periodic} then gives smoothness.

On $[0,L]$ take a trial function equal to $1$ up to $L-\delta$ and
affine from there to $0$ at $L$. Extend it evenly. Since
$a(L-t)\le\delta^2+3t^2$ and $a\ge1/2$ on $[0,\pi/4]$, the quotient
on the half-interval gives
\[
 \lambda_D\le
 \frac{\delta^{-2}\int_0^\delta(\delta^2+3t^2)\dd t}{\pi/8}
 =\frac{16\delta}{\pi}.
\]
For $0\le t\le s\le L$, \eqref{eq:width} gives $a(s)\le3a(t)$.
If $f(0)=0$, Cauchy--Schwarz implies
\[
 a(s)|f(s)|^2\le 3s\int_0^s a(t)|f'(t)|^2\dd t,\qquad
 \int_0^L a|f|^2\ds\le\frac{3L^2}{2}\int_0^L a|f'|^2\ds .
\]
Apply this inequality on the four quarter arcs, starting at $0$ or
$\pi$ and moving toward a passage. It applies simultaneously to
all $f$ in the codimension-two subspace $f(0)=f(\pi)=0$ of
$H^1(\T)$. Every three-dimensional trial space meets this subspace
nontrivially. The min--max principle gives $\lambda_2\ge2/(3L^2)$.

Now $0<\lambda_D<\lambda_2$, so $\lambda_D=\lambda_1$ is simple.
On $(0,L]$ positivity in the open half-interval gives
\begin{equation}\label{eq:fluxv}
 a(s)v'(s)=-\lambda\int_0^s a(t)v(t)\dd t<0.
\end{equation}
Reflection proves the remaining monotonicity, and evaluation of
\eqref{eq:periodic} at zero gives the second derivative.
\end{proof}

\begin{proposition}\label{prop:asym}
The small eigenvalue of the weighted problem satisfies
\begin{equation}\label{eq:asym}
 \lambda_1(\delta)\sim\frac{16\sqrt3}{3\pi^2}\,\delta
 \qquad(\delta\downarrow0).
\end{equation}
\end{proposition}
\begin{proof}
Set $w_\delta=v/v(0)$ and $I_\delta(s)=\int_0^s a_\delta(t) w_\delta(t)\dd t$.
By \eqref{eq:fluxv} and the
endpoint values $1,0$,
\[
 \frac{1}{\lambda_1(\delta)}
   =\int_0^L \frac{I_\delta(s)}{a_\delta(s)}\ds .
\]
On $[0,L]$ we have $0\le w_\delta\le1$, and \eqref{eq:fluxv} implies
$w_\delta\to1$ uniformly on each $[0,L-\eta]$, $\eta>0$.
Dominated convergence gives uniform convergence of $I_\delta$ to
$I_0(s)=\int_0^s a_0(t)\dd t$, with $I_0(L)=3\pi/8$.
After setting $s=L-\delta x$, the expression for
$\delta/\lambda_1(\delta)$ becomes
\[
 \int_0^{L/\delta}
 \frac{I_\delta(L-\delta x)}
 {1+\delta^{-2}\sin^2(\delta x)(1+2\cos^2(\delta x))}\dd x .
\]
Extend the integrand by zero. It is bounded by $C/(1+x^2)$ since
$\sin t\ge2t/\pi$ on $[0,L]$. Its integral tends to
$(3\pi/8)\int_0^\infty(1+3x^2)^{-1}\dd x=3\pi^2/(16\sqrt3)$.
\end{proof}

\subsection{Spectral convergence and symmetries}
For the rest of this section and all of Section~\ref{sec:profile}
we fix $0<\delta<1/(24\pi)$. Constants and thresholds for $\eps$
may depend on $\delta$ and $n$. We write
$\mu_j=\mu_j(\Omega_{\delta,\eps})$, $\mu=\mu_1$, $U=u\circ F_\eps$,
and normalize by
\begin{equation}\label{eq:tnorm}
 \int_{\Omega_{\delta,\eps}}u^2\dd X=\eps^m,\qquad
 \int_Q aJ U^2\ds\dd z=1 .
\end{equation}
These equalities are equivalent. Put
\[
 b=h'/h,\qquad D=\partial_s-bz\cdot\nabla_z .
\]
The tangential component of the physical gradient is $J^{-1}DU$
and its normal components in the moving frame are
$(\eps h)^{-1}\nabla_zU$. Dividing the weak equation by $\eps^m$
gives, with the measure $\dd s\dd z$ understood,
\begin{equation}\label{eq:tweak}
 \int_Q\left(\frac{a}{J}DU\,D\phi+
       \frac{aJ}{\eps^2h^2}\nabla_zU\cdot\nabla_z\phi\right)
       =\mu\int_Q aJ U\phi\qquad(\phi\in H^1(Q)).
\end{equation}
Test functions are periodic in $s$ and unrestricted on the fiber boundary.

\begin{lemma}\label{lem:tconv}
For every fixed $j$, $\mu_j\to\lambda_j$ as $\eps\downarrow0$.
For sufficiently small $\eps$, $\mu$ is simple. Orient $U$ by
$\int_Q aUv>0$. Then $U\to v$ in $L^2(Q)$ and
\begin{equation}\label{eq:Usyms}
 U(-s,z)=U(s,z),\quad U(\pi-s,z)=-U(s,z),\quad
 U(s+\pi,z)=-U(s,z).
\end{equation}
In addition $U(s,z_1,-z')=U(s,z_1,z')$ when $m>1$.
In physical coordinates $u(-X)=-u(X)$.
\end{lemma}

\begin{proof}
Write $\mathcal D_\eps U$ for the column with blocks $U_s$ and
$\eps^{-1}\nabla_zU$. Relative to these derivatives the energy matrix is
\begin{equation}\label{eq:tM}
 M_\eps=
 \begin{pmatrix}
 a/J & -\eps ba z^{\mathsf T}/J\\
 -\eps ba z/J & (aJ/h^2)I_m+\eps^2 b^2(a/J)z\otimes z
 \end{pmatrix}.
\end{equation}
It converges smoothly to $\diag(a,(a/h^2)I_m)$, so the energy controls
$\|\mathcal D_\eps U\|_2^2$ uniformly.

Extend the first $j+1$ weighted eigenfunctions constantly in $z$.
On their span the energy and mass converge to the two one-dimensional
forms with common factor $\omega_m$, uniformly on bounded sets.
Min--max gives $\limsup\mu_j\le\lambda_j$. For a subsequence realizing
the lower limit take the first $j+1$ eigenfunctions orthonormal in
$L^2(Q,aJ)$. They are bounded in $H^1(Q)$ and their transverse
gradients are $O(\eps)$ in $L^2$. After further extraction the
eigenvalues converge and the functions converge weakly in $H^1$ and
strongly in $L^2$ to functions of $s$ alone. Their limits are
orthonormal for $\omega_m a\ds$. Tests independent of $z$ in
\eqref{eq:tweak} give \eqref{eq:periodic} at the corresponding limiting
eigenvalues. Applying min--max to the span of the limits proves the
opposite inequality.

Simplicity and the signed limit follow from Lemma~\ref{lem:sep}.
Reflection of either of the first two physical coordinates acts by a
sign on this simple eigenspace. These reflections correspond to
$s\mapsto-s$ and $s\mapsto\pi-s$ with $z$ fixed. Their signs agree
with those of $v$ by the nonzero integral against $av$. The same
argument for reflection of the remaining coordinates gives the
additional symmetry. Finally,
$-F_\eps(s,z_1,z')=F_\eps(s+\pi,z_1,-z')$.
\end{proof}

\section{Interior extrema and the effect of cutting the tube}\label{sec:profile}
The limiting function $v$ is constant on each cross-section. We first
obtain convergence of the fluctuations about the sectional mean.
The leading fluctuation vanishes at $s=0,\pi$, but its second
longitudinal derivative determines the variation on these two sections.

\subsection{A uniform transverse estimate}
For a function $W$ on $Q$ define
\[
 \bar W(s)=\frac1{\omega_m}\int_{B^m}W(s,z)\dd z,\qquad
 \mathcal P W=W-\bar W .
\]
The mean is unweighted, so $\mathcal P$ commutes with $\partial_s$.
For $r,k\ge0$ we abbreviate $C^k(\T;H^r(B^m))$ by $C_s^k H_z^r$.

\begin{proposition}\label{prop:cor}
For every nonnegative integer $\ell$, the following limits hold
in $C^\ell(\overline Q)$.
\begin{equation}\label{eq:correct}
 U\longrightarrow v,\qquad
 W_\eps:=\frac{\mathcal P U}{\eps^2}
 \longrightarrow g(s)(|z|^2-c_m),\qquad
 g=\tfrac12 hh'v',\quad c_m=\frac{m}{m+2}.
\end{equation}
\end{proposition}

\begin{proof}
For fixed $\eps$ the eigenfunction is smooth up to the boundary.
For every integer $k\ge0$ we first claim
\begin{equation}\label{eq:tenergy}
 \|\partial_s^k U\|_2+\|\mathcal D_\eps\partial_s^kU\|_2\le C_k .
\end{equation}
The case $k=0$ follows from \eqref{eq:tweak}. Writing
$U_k=\partial_s^kU$ and $\rho=aJ$, we obtain
\begin{align*}
 \int_Q M_\eps \mathcal D_\eps U_k\cdot \mathcal D_\eps\phi
 &=\mu\int_Q \rho U_k\phi\\
 &\quad+\sum_{i=1}^k\binom ki\left[
 \mu\int_Q(\partial_s^i\rho)U_{k-i}\phi
 -\int_Q(\partial_s^iM_\eps)\mathcal D_\eps U_{k-i}\cdot \mathcal D_\eps\phi\right].
\end{align*}
Indeed, test with $(-1)^k\partial_s^k\phi$ for smooth $\phi$ and
integrate by parts only in $s$. At order $k\ge1$, the preceding order
bounds $\|U_k\|_2$. Taking $\phi=U_k$, uniform ellipticity and the
bounded coefficient derivatives give
$c\|\mathcal D_\eps U_k\|_2^2\le C_k(1+\|\mathcal D_\eps U_k\|_2)$ by induction.
This proves \eqref{eq:tenergy}, hence boundedness of $U$ in
$C_s^k H_z^1$ for every $k$ by one-dimensional Sobolev embedding.

For the transverse estimate put
\begin{equation}\label{eq:fluxdef}
 P=\frac aJ DU,\qquad
 \mathcal B=\frac{aJ}{\eps^2h^2}\nabla_zU-bzP .
\end{equation}
Equation \eqref{eq:tweak} gives the equation and boundary condition
\begin{equation}\label{eq:tflux}
 -\Div_z\mathcal B=P_s+\mu aJ U,\qquad
 \mathcal B\cdot\nu_z=0\quad (|z|=1).
\end{equation}
Substitute for $P$ in the transverse flux and use
$\nabla_z U=\eps^2\nabla_z W_\eps$. At each fixed $s$ this gives
\begin{equation}\label{eq:fiberform}
 \int_{B^m} C_\eps\nabla_z W_\eps\cdot\nabla_z\psi
 =\int_{B^m}(q_\eps\psi+V_\eps\cdot\nabla_z\psi)
 \qquad(\psi\in H^1(B^m)),
\end{equation}
where
\[
 C_\eps=\frac{aJ}{h^2}I_m+\eps^2b^2\frac aJ z\otimes z,\qquad
 q_\eps=P_s+\mu aJU,\qquad V_\eps=b\frac aJ z U_s .
\]
In particular $\int_{B^m}q_\eps=0$. The matrices $C_\eps$ are uniformly
elliptic with uniform bounds on all fixed orders of derivatives.

We give the regularity argument on the fixed ball to track all powers
of $\eps$. For the zero-mean solution $w$ of \eqref{eq:fiberform}
with data $q,V$, the conormal estimates for a smooth domain give
\begin{equation}\label{eq:fiberest}
 \|w\|_{H^{r+1}(B^m)}
 \le C_r\big(\|q\|_{H^{r-1}(B^m)}+\|V\|_{H^r(B^m)}\big),
 \qquad r\ge1 .
\end{equation}
Indeed the interior datum is $q-\Div_z V$ and the boundary datum
is $V\cdot\nu_z$. The trace inequality bounds it in $H^{r-1/2}$.
The energy estimate and the mean-zero Poincar\'e inequality absorb the
lower-order norm. The constants are uniform by ellipticity and the
coefficient bounds, as in the standard boundary estimates
\cite[Chapter~4]{McLean}. For $m=1$ the same estimate follows directly
by integrating the flux from $-1$.

Suppose that $U$ is bounded in $C_s^kH_z^r$ for every $k$, initially
with $r=1$. Then $q_\eps$ and $V_\eps$ are bounded in $C_s^kH_z^{r-1}$
and $C_s^kH_z^r$, respectively, for every $k$. Estimate
\eqref{eq:fiberest} bounds $W_\eps$ in $C_s^0H_z^{r+1}$. Differentiating
\eqref{eq:fiberform} $k$ times in $s$ adds to the vector datum the terms
\[
 -\sum_{i=1}^k\binom ki(\partial_s^i C_\eps)
                   \nabla_z\partial_s^{k-i}W_\eps .
\]
These are bounded in $H_z^r$ by induction on $k$ at the current
order $r$. The differentiated functions have zero mean, so the same
estimate bounds $W_\eps$ in $C_s^k H_z^{r+1}$ for all $k$.
Now $U=\bar U+\eps^2W_\eps$ and \eqref{eq:tenergy} controls every
derivative of $\bar U$. This proves the induction step in $r$.

Sobolev embedding and compactness give subsequential convergence of
$U,W_\eps$ in every fixed $C^\ell$ norm. The first limit is $v$ by
Lemma~\ref{lem:tconv}. Then $q_\eps\to(av')'+\lambda av=0$,
$V_\eps\to ba z v'$ and $C_\eps\to(a/h^2)I_m$. The limiting equation
\eqref{eq:fiberform} has the unique zero-mean solution
$\tfrac12hh'v'(|z|^2-c_m)$, since the average of $|z|^2$ on $B^m$
is $c_m$. Uniqueness identifies the full limit.
\end{proof}

\subsection{The fourth-order profile at an extremal section}
\begin{theorem}\label{thm:profile}
Let $f_\eps(z)=U(0,z)$ and
\begin{equation}\label{eq:A}
 A=H^3 h''(0)\lambda v(0)>0 .
\end{equation}
For fixed $\delta$ as above,
\begin{equation}\label{eq:profile}
 \frac{f_\eps(z)-f_\eps(0)}{\eps^4}
 \longrightarrow \frac{A}{4(m+2)}\big(|z|^4-2|z|^2\big)
 \quad\text{in } C^2(\overline{B^m}).
\end{equation}
For all sufficiently small $\eps$, $f_\eps$ has exactly one critical
point $z_\eps$ in $B^m$. It is a nondegenerate global maximum on
$\overline{B^m}$ and $z_\eps\to0$.
\end{theorem}
\begin{proof}
At $s=0$ one has $b=0$, $J=1$, $J_s=0$ and $\nabla_z J=0$ by
\eqref{eq:jets}. Hence
\[
 P_s(0,z)=a(0)[U_{ss}-b'(0)z\cdot\nabla_zU]_{s=0},\qquad
 \mathcal B(0,z)=\frac{a(0)}{\eps^2H^2}\nabla_z f_\eps(z).
\]
Consequently \eqref{eq:tflux} becomes
\begin{equation}\label{eq:exact}
 \Delta_z f_\eps=-\eps^2 H^2
 [U_{ss}+\mu U-b'(0)z\cdot\nabla_zU]_{s=0},\qquad
 \partial_{\nu_z} f_\eps=0\quad\text{on }\partial B^m.
\end{equation}
The Laplacian has zero mean by the boundary condition. Subtract
the mean on both sides to eliminate every correction to $\bar U$.
Since $\mathcal P$ commutes with $\partial_s$,
\begin{equation}\label{eq:projected}
 \frac{\Delta_z f_\eps}{\eps^4}=
 -H^2\big[\partial_s^2 W_\eps+\mu W_\eps
           -b'(0)\mathcal P(z\cdot\nabla_z W_\eps)\big]_{s=0}.
\end{equation}
In \eqref{eq:correct} we have $g(0)=0$ and
\[
 g''(0)=Hh''(0)v''(0)=-Hh''(0)\lambda v(0).
\]
Thus the right side of \eqref{eq:projected} converges, with all
fixed orders of derivatives, to $A(|z|^2-c_m)$. The polynomial
\[
 \mathcal F(z)=\frac{A}{4(m+2)}(|z|^4-2|z|^2)
\]
has this Laplacian, zero normal derivative at $|z|=1$ and value
zero at the origin. Apply the mean-zero Neumann estimate
\eqref{eq:fiberest} with coefficient matrix $I_m$ to
$\mathcal P(f_\eps/\eps^4-\mathcal F)$.
Taking $r>1+m/2$ gives convergence to zero in $C^2$ by Sobolev embedding. Subtracting the value at the
origin proves \eqref{eq:profile}.

Write $r=|z|$. The limiting profile has
\[
 \mathcal F_r=\frac{A}{m+2}(r^3-r),\qquad
 \mathcal F_{rr}=\frac{A}{m+2}(3r^2-1).
\]
Its Hessian is uniformly negative definite for $r\le1/3$.
Convergence and the strict maximum of $\mathcal F$ at zero place
every maximizer of $f_\eps$ in this smaller ball, where strict
concavity gives uniqueness and nondegeneracy. Also $z_\eps\to0$.
On $1/3\le r\le3/4$ the radial derivative of $f_\eps$ is strictly
negative. On $3/4\le r\le1$ the radial second derivative is strictly
positive. Integrating back from the exact condition
$\partial_r f_\eps=0$ at $r=1$ shows that $\partial_r f_\eps<0$
also for $3/4\le r<1$. This excludes every other interior critical
point, including those that might approach the sphere.
\end{proof}

\subsection{Global extrema and the physical Hessian}
\begin{proposition}\label{prop:crit}
For fixed $\delta$ and sufficiently small $\eps$ the only interior
critical points in $\Omega=\Omega_{\delta,\eps}$ are
\[
 p_+=F_\eps(0,z_\eps),\qquad p_-=F_\eps(\pi,z_\eps)=-p_+.
\]
They satisfy \eqref{eq:ext}. In the orthonormal frame $(\bt(0),E(0))$,
\begin{equation}\label{eq:hess}
 D^2u(p_+)=
 \begin{pmatrix}
 -\lambda v(0)+o(1)&0\\
 0&-\dfrac{A\eps^2}{(m+2)H^2}I_m+o(\eps^2)
 \end{pmatrix},
 \qquad D^2u(p_-)=-D^2u(p_+).
\end{equation}
With the normalization \eqref{eq:tnorm},
\begin{equation}\label{eq:surplus}
 u(p_+)-\max_{\partial\Omega}u
 =\min_{\partial\Omega}u-u(p_-)
 =\frac{A}{4(m+2)}\eps^4+o(\eps^4).
\end{equation}
\end{proposition}
\begin{proof}
The identities \eqref{eq:Usyms} give $U_s(0,z)=U_s(\pi,z)=0$.
By \eqref{eq:vmon} and Proposition~\ref{prop:cor}, $U_{ss}<0$ on a
fixed neighborhood of $s=0$, uniformly in $\overline{B^m}$, and
$U_{ss}>0$ near $\pi$. In the intervening compact interval
$U_s\to v'<0$ uniformly. Integrating from $0$ and from $\pi$ in
the respective neighborhoods gives
\begin{equation}\label{eq:monotube}
 U_s(s,z)<0\quad(0<s<\pi,\ |z|\le1).
\end{equation}
Reflection gives the opposite sign for $\pi<s<2\pi$. Thus each
curve at fixed $z$ has its unique maximum at $s=0$ and unique minimum
at $s=\pi$. Theorem~\ref{thm:profile} and the symmetries now give
the two interior critical points and global uniqueness of the extrema.
For $m>1$ the $z'$ component of $z_\eps$ vanishes by uniqueness and
reflection. Equivalently the antipodal relation follows directly
from oddness of $u$. The maximum on $\partial\Omega$ equals
$\max_{|z|=1} f_\eps(z)$. Formula \eqref{eq:profile} is uniform there,
and $z_\eps\to0$, which gives \eqref{eq:surplus}. The boundary
maximum is positive for small $\eps$ since $f_\eps\to v(0)>0$.

At $p_+$ the physical gradient vanishes, so the chain rule gives
$D^2U=(DF_\eps)^{\mathsf T}D^2u\,DF_\eps$. At $s=0$ the derivative
blocks of $F_\eps$ are $\bt(0)$ and $\eps H E(0)$, and
$\nabla_z U_s=0$ by reflection. The normal block of the physical
Hessian is therefore $D_z^2 f_\eps(z_\eps)/(\eps H)^2$.
Equations \eqref{eq:correct} and \eqref{eq:profile} give
\eqref{eq:hess}, and oddness gives the Hessian at $p_-$.
\end{proof}

\begin{proof}[Proof of Theorem~\ref{thm:neg}\textup{(i)}]
Given $K>1$, choose $0<\delta<1/(24\pi K)$, for instance
$\delta=1/(48\pi K)$. Fix this $\delta$ and take $\eps$ small
enough for the embedding in \eqref{eq:F} and Proposition~\ref{prop:crit}.
By Lemmas~\ref{lem:sep} and~\ref{lem:tconv} we can also require
\[
 \mu_1<\frac{32\delta}{\pi},\qquad
 \mu_2>\frac{4}{3\pi^2},\qquad
 \frac{\mu_2}{\mu_1}>\frac{1}{24\pi\delta}>K.
\]
Take $G=\Omega_{\delta,\eps}$. Every first positive eigenfunction
is a nonzero scalar multiple of the chosen one. Changing the sign
interchanges the extrema.
\end{proof}

\begin{remark}[The planar case and the order of the limits]
For $n=2$ we have $m=1$, $h=a_\delta$, $H=1+\delta^2$ and $h''(0)=2$.
The cross-section is $[-1,1]$ and \eqref{eq:profile} becomes
\[
 \frac{f_\eps(z)-f_\eps(0)}{\eps^4}
 \longrightarrow \frac{H^3\lambda v(0)}6(z^4-2z^2)
 \quad\text{in }C^2([-1,1]).
\]
The only boundary critical points are the four points with $s=0,\pi$
and $z=\pm1$. All are saddles, since at the upper two
$U_{ss}<0$, $U_{sz}=0$ and
$f_\eps''(\pm1)=(2A/3)\eps^4+o(\eps^4)>0$.
The signs reverse at the lower two.

In every dimension the two limits are taken in a specified order.
Proposition~\ref{prop:asym} gives
\[
 \lim_{\delta\downarrow0}\ \lim_{\eps\downarrow0}
       \frac{\mu_1(\Omega_{\delta,\eps})}{\delta}
       =\frac{16\sqrt3}{3\pi^2}.
\]
For fixed $\delta$ the normalization-independent relative excess is
\[
 1-\frac{\max_{\partial\Omega}u}{u(p_+)}
   =\frac{H^3h''(0)\lambda}{4(m+2)}\eps^4+o(\eps^4).
\]
All estimates here allow dependence on the fixed passage parameter.
\end{remark}

\subsection{Cutting the tube along the extremal sections}
\begin{proof}[Proof of Corollary~\ref{cor:cut}]
The fixed plane of the reflection $X_1\mapsto-X_1$ intersects $G$
exactly in the sections $s=0,\pi$. Indeed, that reflection sends
$F_\eps(s,z)$ to $F_\eps(-s,z)$ and the coordinates are injective.
The connected half $G^+$ is the image of $(0,\pi)\times B^m$, as
seen by evaluating at $s=L,z=0$. It is Lipschitz, with two flat
caps meeting the lateral boundary orthogonally.

Even extension from $G^+$ to $G$ doubles the squared $L^2$ norm and
the Dirichlet energy. It maps $H^1(G^+)$ into $H^1(G)$ since the
traces match on the cut. The min--max principle gives
$\mu_j(G^+)\ge\mu_j(G)$ for every $j$. By \eqref{eq:Usyms} the first
positive mode is even across the cut. Its restriction has zero mean
and unchanged Rayleigh quotient, so equality holds at $j=1$. This
also proves simplicity on $G^+$. Equation \eqref{eq:monotube}
rules out every interior critical point. The extrema $p_\pm$ are
retained in the relative interiors of the caps since $|z_\eps|<1$.
\end{proof}

\subsection{Spectral continuity and stability}
We give two compactness statements for use here, in the approximation
of star-shaped domains and in the perturbation of the ball. The first
allows Lipschitz domains. The second gives convergence of derivatives
on smooth domains even when an eigenvalue splits.

\begin{lemma}\label{lem:continuity}
Let $P$ be a fixed bounded connected Lipschitz domain and let $F_j$ be
uniformly bi-Lipschitz maps on $\overline P$ onto their images.
Suppose $DF_j\to I$ almost everywhere in $P$.
Then $\mu_i(F_j(P))\to\mu_i(P)$ for each fixed $i$.
If $\mu_1(P)$ is simple, the first positive eigenvalues are eventually
simple and, after normalization and orientation, the
corresponding eigenfunctions pulled back to $P$ converge uniformly on
$\overline P$ to the first positive eigenfunction on $P$.
\end{lemma}
\begin{proof}
The coefficients on $P$ are
$J_j=|\det DF_j|$ and $A_j=J_j DF_j^{-1}DF_j^{-T}$, where the inverses
refer to the derivative matrices. These coefficients are uniformly
bounded and elliptic, with $J_j$ bounded away from zero, and converge
a.e.\ to $1$ and $I$. Upper bounds for each fixed eigenvalue follow by
testing on the corresponding finite-dimensional spectral subspace of
$P$ and using dominated convergence. For the reverse bounds, a finite
family of $J_j$-orthonormal eigenfunctions of bounded eigenvalues is
bounded in $H^1(P)$. Along subsequences it converges weakly in $H^1$
and strongly in $L^2$. The limits are orthonormal. Since
$A_j\nabla\psi\to\nabla\psi$ strongly in $L^2$ for each $\psi\in H^1$,
they solve the limiting equations. Min--max gives the lower bounds.
This part of the proof uses no simplicity assumption. If the first
positive eigenvalue is simple, the gap to the next eigenvalue gives
eventual simplicity.

For uniform convergence, a pulled-back eigenfunction $U_j$ gives a
solution $e^{\sqrt{\lambda_j}t}U_j(X)$ on $P\times(-2,2)$ of the
homogeneous divergence equation with matrix $\diag(A_j,J_j)$ and zero
lateral conormal data. Flatten each Lipschitz boundary patch and reflect
evenly, conjugating the coefficient matrix by the reflection on the
reflected side. The weak equation across the interface follows by
testing with the sum of a test function and its reflection. Interior
De Giorgi--Nash estimates \cite{GT}, applied in finitely many fixed
charts, give a uniform H\"older bound at $t=0$ from the $L^2$ bound.
See also \cite{Nittka} for boundary regularity. Compactness upgrades the
oriented convergence to uniform convergence.
\end{proof}

\begin{lemma}\label{lem:smoothcompact}
Let $P$ be a bounded connected smooth domain and let $\Phi_j\to I$
in $C^{2,\alpha}(\overline P)$ for $0<\alpha<1$, with each $\Phi_j$
a diffeomorphism onto its image. For any isolated Neumann eigenvalue
of $P$ of multiplicity $d$, choose an orthonormal family of $d$
eigenfunctions on $\Phi_j(P)$ corresponding to the eigenvalues
converging to it. Along a subsequence the pullbacks converge in
$C^2(\overline P)$ to an orthonormal basis of the limiting eigenspace.
For a simple eigenvalue the whole sequence converges after orientation.
\end{lemma}
\begin{proof}
By Lemma~\ref{lem:continuity} the eigenvalue group has size $d$ for
all sufficiently large $j$. For a member of this family
let $w_j$ be its pullback and $\lambda_j$ its eigenvalue. Then
\[
 \int_P A_j\nabla w_j\cdot\nabla\psi
 =\lambda_j\int_PJ_jw_j\psi
 \qquad(\psi\in H^1(P)),
\]
where $A_j\to I$ and $J_j\to1$ in $C^{1,\alpha}$.
The lift and reflection in Lemma~\ref{lem:continuity} give a uniform
$C^{0,\beta}$ bound for some $0<\beta<\alpha$.

To pass from the weak equation to a uniform boundary estimate, set
\[
 \begin{aligned}
 \mathcal L_j z&=\big(-\Div(A_j\nabla z)+J_jz,\,
                              (A_j\nabla z)\cdot\nu\big),\\
 \mathcal L_j&: C^{2,\beta}(\overline P)\longrightarrow
 C^{0,\beta}(\overline P)\times C^{1,\beta}(\partial P).
 \end{aligned}
\]
The coefficient convergence gives operator norm convergence to
$\mathcal L_0=(-\Delta+1,\partial_\nu)$, an isomorphism by
\cite[Theorem~5.2]{Nardi} and the bounded inverse theorem.
For large $j$ we have
$\|\mathcal L_0^{-1}(\mathcal L_j-\mathcal L_0)\|<1/2$,
so $\|\mathcal L_j^{-1}\|\le2\|\mathcal L_0^{-1}\|$.
Thus $z_j=\mathcal L_j^{-1}\big((1+\lambda_j)J_jw_j,0\big)$
is uniformly bounded in $C^{2,\beta}$. Subtracting the shifted
weak equations for $z_j$ and $w_j$ and testing with $e_j=z_j-w_j$
gives
\[
 \int_P A_j\nabla e_j\cdot\nabla e_j+
 \int_P J_j |e_j|^2=0.
\]
Uniform ellipticity and positivity of $J_j$ give $z_j=w_j$.
This proves the uniform $C^{2,\beta}$ estimate.
Compact embedding into $C^2(\overline P)$, applied to all $d$ members,
and the limiting weak equation prove the claim. By the chain rule
the physical gradients and Hessians evaluated at $\Phi_j(X)$ also
converge uniformly to those of their limits at $X$.
\end{proof}

\begin{corollary}[Stability of the interior extrema]\label{cor:stable}
Fix a closed tube $\Omega$ constructed in Theorem~\ref{thm:neg}\textup{(i)}
with $\eps$ sufficiently small. For $0<\alpha<1$, the spectral
inequality \eqref{eq:gap}, the two strict nondegenerate interior
extrema and the absence of other interior critical points persist on
$\Phi(\Omega)$ for diffeomorphisms $\Phi$ sufficiently close to the
identity in $C^{2,\alpha}(\overline\Omega)$. The perturbations need not
preserve either reflection. Real analytic diffeomorphisms on a
neighborhood of the closure also preserve analyticity of the boundary.
\end{corollary}
\begin{proof}
Every boundary critical point lies on $s=0$ or $s=\pi$ by
\eqref{eq:monotube}. At $s=0$, $|z|=1$ the unit outer normal is
$E(0)z$ and
\[
 D^2u[\nu,\nu]=\frac{\partial_r^2 f_\eps(z)}{(\eps H)^2}>0
\]
by \eqref{eq:profile}. The sign reverses at $s=\pi$. Thus the normal
second derivative never vanishes at a boundary critical point,
even when the transverse boundary has positive dimension.

For $\Phi_j\to I$ as above, the compactness result in
Lemma~\ref{lem:smoothcompact} gives convergence of the eigenvalues
and signed $C^2$ convergence of the normalized eigenfunctions after
pullback. The strict ratio persists. In small disjoint balls about
the two extrema the pulled-back Hessians retain their strict signs.
The strict separation from the values outside these balls gives
existence and uniqueness of the corresponding global extrema.
Any additional interior critical points $X_j$ in the physical domains outside these neighborhoods
would have to approach a boundary critical point $P$ of $u$ along a
subsequence. At a nearest boundary point $P_j$ write
$X_j=P_j-d_j\nu_j$, where $\nu_j$ is the unit outer normal.
The Neumann condition and $\nabla u_j(X_j)=0$ give
\[
 0=\frac{\partial_{\nu_j}u_j(X_j)-\partial_{\nu_j}u_j(P_j)}{d_j}
 =-\int_0^1 D^2u_j(P_j-td_j\nu_j)[\nu_j,\nu_j]\dd t .
\]
The right side tends to $-D^2u(P)[\nu(P),\nu(P)]\ne0$, a contradiction.
\end{proof}

\section{An angular network with a uniform Poincar\'e inequality}
\label{sec:grid}

We turn to Theorem~\ref{thm:neg}\textup{(ii)}. The domains now contain
the origin. A uniform estimate in the angular variables will ensure
that only one positive eigenvalue can be much smaller than $R^{-2}$.
This construction requires $n\ge3$ throughout Sections~\ref{sec:grid}
and~\ref{sec:negative}.

We use a cubical parametrization of the sphere as in \cite{AB}.
Write $p=n-1\ge2$ and $\Sigma=\partial[-1,1]^n$. The map
$\pi(X)=X/|X|$ sends $\Sigma$ bi-Lipschitzly onto $\sph$. On each
face its surface Jacobian is smooth and bounded above and below by
positive dimensional constants. We write $\dd\sigma$ for the usual
surface measure on $\sph$.

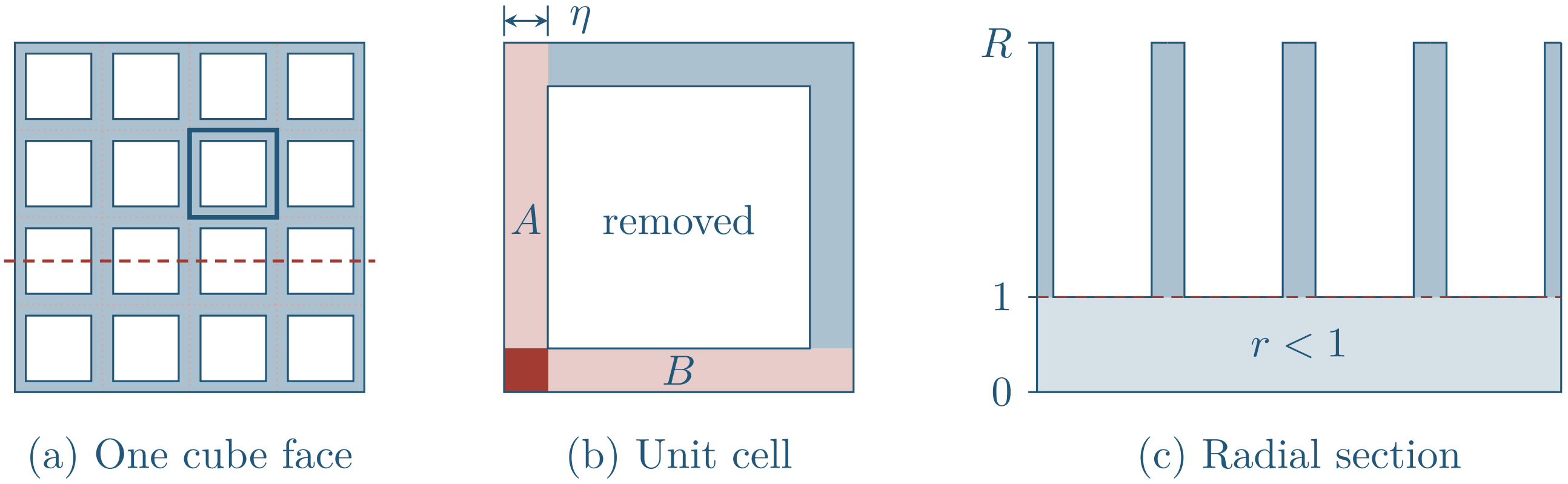
\begin{figure}[!tb]
\centering\resizebox{\textwidth}{!}{%
\begin{tikzpicture}[x=1cm,y=1cm,font=\small,ink,
 line width=.5pt]
\colorlet{mesh}{figblue!29!figfill}
\colorlet{slab}{figred!26!white}
\begin{scope}
\fill[mesh] (0,0) rectangle (3.2,3.2);
\foreach \i in {0,...,3}{
 \foreach \j in {0,...,3}{
 \draw[fill=white] (.8*\i+.1,.8*\j+.1) rectangle
 (.8*\i+.7,.8*\j+.7);
 }}
\foreach \i in {1,2,3}{
 \draw[white!55!sea,densely dotted] (.8*\i,0)--(.8*\i,3.2);
 \draw[white!55!sea,densely dotted] (0,.8*\i)--(3.2,.8*\i);
}
\draw (0,0) rectangle (3.2,3.2);
\draw[very thick,ink] (1.6,1.6) rectangle (2.4,2.4);
\draw[thick,densely dashed,sea] (-.1,1.2)--(3.3,1.2);
\node[anchor=north] at (1.6,-.26) {(a) One cube face};
\end{scope}
\begin{scope}[shift={(4.48,0)}]
\fill[mesh] (0,0) rectangle (3.2,3.2);
\fill[slab] (0,0) rectangle (3.2,.4);
\fill[slab] (0,0) rectangle (.4,3.2);
\fill[sea] (0,0) rectangle (.4,.4);
\draw[fill=white] (.4,.4) rectangle (2.8,2.8);
\draw (0,0) rectangle (3.2,3.2);
\node at (1.6,1.58) {removed};
\node at (.2,1.58) {$A$};
\node at (1.6,.2) {$B$};
\draw (0,3.26)--(0,3.54) (.4,3.26)--(.4,3.54);
\draw[<->,>=stealth] (0,3.4)--(.4,3.4);
\node[anchor=west] at (.45,3.41) {$\eta$};
\node[anchor=north] at (1.6,-.26) {(b) Unit cell};
\end{scope}
\begin{scope}[shift={(9.36,0)}]
\fill[mesh!50] (0,0) rectangle (4.8,.87);
\foreach \i in {0,1,2,3}{
 \fill[mesh] (1.2*\i,.87) rectangle (1.2*\i+.15,3.2);
 \fill[mesh] (1.2*\i+1.05,.87) rectangle (1.2*\i+1.2,3.2);
 \draw (1.2*\i,3.2)--(1.2*\i+.15,3.2)--(1.2*\i+.15,.87)
       --(1.2*\i+1.05,.87)--(1.2*\i+1.05,3.2)--(1.2*\i+1.2,3.2);
}
\draw (0,3.2)--(0,0)--(4.8,0)--(4.8,3.2);
\draw[sea,densely dashed] (0,.87)--(4.8,.87);
\foreach \h/\t in {0/0,.87/1,3.2/R}{
 \draw (0,\h)--(-.08,\h) node[left] {$\t$};
}
\node at (2.4,.44) {$r<1$};
\node[anchor=north] at (2.4,-.26) {(c) Radial section};
\end{scope}
\end{tikzpicture}
}
\caption{The construction in dimension three. Shading marks retained
points. Each of the sixteen cells in (a) has a square hole. In (b)
two adjacent slabs overlap in the dark square. In (c) the horizontal
coordinate runs along the dashed line in (a), and the vertical
coordinate is the radius. Widths are enlarged for clarity.}
\label{fig:grid}
\end{figure}

Divide each face into $M^p$ congruent cubes of side $h=2/M$, matching
across edges. Fix $0<\eta<1/4$. In each cell remove the closed
concentric cube of side $(1-2\eta)h$. The remaining relatively open
subset of $\Sigma$ projects onto $S_h\subset\sph$. Set
\begin{equation}\label{eq:theta}
 \theta=1-(1-2\eta)^p,\qquad
 \theta_h=\frac{|S_h|}{|\sph|}.
\end{equation}
We suppress the dependence on $\eta$ in the notation. Figure~\ref{fig:grid} illustrates
the cell geometry and the radial construction below. The set $S_h$
is connected since $p\ge2$. All signed coordinate permutations
preserve it. We use $C_n,c_n$ for positive dimensional constants,
which may change from line to line.

\begin{lemma}\label{lem:angular}
For all $M\ge1$ and $0<\eta<1/4$,
\begin{align}
 c_n\theta\le\theta_h&\le C_n\theta,\label{eq:density}\\
 \int_{S_h}|w-w_{S_h}|^2\dd\sigma
 &\le C_n\int_{S_h}|\nabla_S w|^2\dd\sigma
 \qquad(w\in H^1(S_h)),\label{eq:angP}\\
 \left|\int_{\sph}(\mathbf1_{S_h}-\theta)\varphi\dd\sigma\right|
 &\le C_n h^{1/2}\|\varphi\|_{H^{1/2}(\sph)} .
 \label{eq:tracecancel}
\end{align}
Here $w_A$ denotes the average of $w$ over $A$ with respect to the
indicated measure. In particular $\theta_h\to\theta$ as $M\to\infty$.
\end{lemma}

\begin{proof}
The Jacobian bounds give \eqref{eq:density}. For \eqref{eq:angP}
we first work with flat measure on the cube faces. On the reference
cell $Y=(0,1)^p$ the retained set
$L=Y\setminus[\eta,1-\eta]^p$ is the union of the $2p$ slabs
along its faces, each of width $\eta$. For a slab $A$, the rectangular
Poincar\'e inequality has a constant independent of $\eta$, by applying
the interval inequality successively in its coordinates. For two
slabs $A,B$ with different normal directions,
\begin{equation}\label{eq:slab}
 |w_A-w_{A\cap B}|^2\le
 \eta^{-1}\int_A|\nabla w|^2 .
\end{equation}
Indeed, in the direction normal to $B$ compare the average on the
unit interval with the average on its end interval of length $\eta$.
The squared difference is at most the integral of the squared derivative
on the unit interval. Averaging over the remaining coordinates gives
\eqref{eq:slab}. Interchanging the slabs bounds their mean difference.
For opposite slabs use an intermediate slab in a different direction.
Since $|L|\le2p\eta$, the slab inequalities give
\begin{equation}\label{eq:cell}
 \int_L|w-w_L|^2\le C_n\int_L|\nabla w|^2,\qquad
 |w_L-w_e|^2\le C_n\eta^{-1}\int_L|\nabla w|^2
\end{equation}
for every outer face $e$ of $Y$. In the second inequality we used
$|w_A-w_e|^2\le\eta\int_A|\nabla w|^2$ for the adjacent slab.
This is the step that uses at least two angular coordinates.

Let $m_C$ denote the average on the retained part $L_C$ of a cell $C$.
For neighbors $C\sim D$ their traces on the common face coincide,
also when that face lies on an edge of $\Sigma$. Rescaling
\eqref{eq:cell} gives
\[
 |m_C-m_D|^2\le C_n\eta^{-1}h^{2-p}
  \int_{L_C\cup L_D}|\nabla_\Sigma w|^2 .
\]
In this formula the gradients are taken separately on the cells.
For real numbers $m_C$ with arithmetic mean $\bar m$,
\begin{equation}\label{eq:discrete}
 \sum_C|m_C-\bar m|^2\le C_n M^2
                 \sum_{C\sim D}|m_C-m_D|^2.
\end{equation}
On each face this follows by the one-dimensional telescoping inequality
on a chain of $M$ points and successive averaging in the $p$ directions.
Two adjacent faces unfold into a rectangular grid with longest side
$2M$. Applying the same bound there shows that $M^p$ times the square
of the difference of their means is bounded by $C_nM^2$ times the
edge energy on those faces. The graph of the $2n$ faces is connected
and has bounded size, proving \eqref{eq:discrete}. Multiply \eqref{eq:discrete}
by $|L_C|=\theta h^p$ and insert the estimate for neighboring cells.
Each cell occurs in at most $2p$ pairs, and
\[
 \theta h^p M^2\eta^{-1}h^{2-p}=4\theta/\eta\le8p .
\]
Thus the bound is uniform in both $M$ and $\eta$. Summing the rescaled first
inequality of \eqref{eq:cell} gives the desired estimate with constant
$\bar m$. Transfer by $\pi$ and minimize over constants to obtain
\eqref{eq:angP}.

Finally, on each face let $g=(\varphi\circ\pi)J_\pi$. The flat average
of the indicator on each cell is exactly $\theta$. Subtract $g_C$
on that cell and use
\[
 \int_C|g-g_C|^2
 =\frac1{2|C|}\int_C\int_C|g(s)-g(t)|^2\dd s\dd t
 \le C_n h\int_C\int_C
       \frac{|g(s)-g(t)|^2}{|s-t|^{p+1}}\dd s\dd t .
\]
Cauchy--Schwarz and summation over the cells give
\eqref{eq:tracecancel}, since the sum of the squared face norms of $g$
is bounded by $C_n\|\varphi\|_{H^{1/2}(\sph)}^2$.
\end{proof}

\subsection{The domain and its first two positive eigenvalues}
Choose $R\ge4$, set $\theta=R^{-n}$, and determine $\eta$ from
\eqref{eq:theta}. Define
\begin{equation}\label{eq:domain}
 G_h=B_1\cup\{r\omega:0<r<R,\ \omega\in S_h\},\qquad
 A_h=\{r\omega:1<r<R,\ \omega\in S_h\}.
\end{equation}
The domains are star-shaped about zero. For fixed $h$ they are Lipschitz.
Indeed each angular hole lies strictly inside a face chart. Near a
corner of a hole its exterior is the union of the exterior coordinate
half-spaces of the active faces. At $r=1$ one adds the half-space
$r<1$ to this union. At $r=R$ one intersects the angular exterior
with $r<R$. In local coordinates a direction pointing into all the
indicated half-spaces makes each of them an epigraph. Finite unions
and intersections take minima and maxima of the graph functions.
This proves the assertion at the corners as well as along the edges.

\begin{proposition}\label{prop:gap}
For all $M$ and $R\ge4$,
\begin{equation}\label{eq:twogap}
 \mu_1(G_h)\le C_n R^{-n},\qquad
 \mu_2(G_h)\ge c_n R^{-2}.
\end{equation}
\end{proposition}
\begin{proof}
Take the radial trial function equal to one for $r\le1$, linear from
one to zero on $[1,2]$, and zero thereafter. Its energy is bounded by
$C_n\theta$. Both the unit ball and the part $r>2$ have volume bounded
below by $c_n$ by \eqref{eq:density}. Subtraction of the mean therefore
leaves a squared norm bounded below by $c_n$.

For the lower bound impose zero average separately on $B_1$ and
$A_h$. On the ball use Poincar\'e's inequality. In $A_h$ write
$f(r)$ for the angular average of $w$. Inequality \eqref{eq:angP}
bounds $\|w-f\|_{L^2(A_h)}^2$ by $C_n R^2\|\nabla w\|_{L^2(A_h)}^2$.
For the other component,
\[
 |f(r)-f(R)|^2
 \le \left(\int_r^R t^{1-n}\dd t\right)
      \int_1^R |f'(t)|^2t^{n-1}\dd t .
\]
Multiply by $r^{n-1}$ and integrate. The first factor contributes at
most $C_nR^2$. The weighted average of $f$ is zero, so replacing
$f(R)$ by zero on the left after integration can only decrease it.
Jensen's inequality controls $f'$ by the radial derivative. These two
mean constraints have codimension two in $H^1(G_h)$. The max--min
principle now gives the second inequality.
\end{proof}

\section{Radial approximation and the central maximum}
\label{sec:negative}

\subsection{The radial Neumann problem}
For the rest of the construction we first choose $R$ large and then
let $h\to0$. Constants denoted by $C_R$ can depend on $n$ and $R$.
Define
\[
 b(r)=\begin{cases}1&0<r<1,\\ \theta&1<r<R,\end{cases}
 \qquad P(r)=r^{n-1}b(r).
\]
Consider the first positive radial eigenvalue $\lambda$ of
\begin{equation}\label{eq:Radial}
 -(P v')'=\lambda P v,\qquad v'(0)=v'(R)=0,\qquad
 [v]_1=[Pv']_1=0.
\end{equation}
Here $[\,\cdot\,]_1$ denotes the jump at one. We minimize
$\int_0^R P|v'|^2/\int_0^RPv^2$ on the weighted mean-zero subspace
of radial $H^1(B_R)$. The weight is bounded above and below relative
to $r^{n-1}$ for fixed $R$. Compactness gives the minimum and integration
by parts gives the transmission conditions. At the origin interior
elliptic regularity for the radial solution gives $v'(0)=0$. The trial
function of Proposition~\ref{prop:gap} yields
\begin{equation}\label{eq:lambdarad}
 0<\lambda\le C_nR^{-n}.
\end{equation}

Normalize by $|\sph|\int_0^RPv^2=1$ and $v(0)>0$.
The regular solution of \eqref{eq:Radial} near zero is unique once
$v(0)$ is fixed, as follows also by integrating
$r^{n-1}v'(r)=-\lambda\int_0^r t^{n-1}v(t)\dd t$ twice.
The mode has precisely one sign change. Otherwise a mean-zero linear
combination of the restrictions to two nodal intervals, extended by
zero, would attain the minimum and vanish on an open interval. ODE
uniqueness and the two transmission conditions preclude this.
The integrated equation gives
\begin{equation}\label{eq:decreasing}
 P(r)v'(r)=-\lambda\int_0^r P(t)v(t)\dd t
 =\lambda\int_r^R P(t)v(t)\dd t<0\quad(0<r<R)
\end{equation}
with the common flux at $1$. We use the same letter for the radial
function on $B_R$. In particular $v$ is Lipschitz and
\[
 D^2v(0)=-\lambda v(0)I_n/n.
\]

\subsection{The error is a trace functional}
Choose $R$ so large that $\lambda<c_n R^{-2}/2$, with $c_n$
from \eqref{eq:twogap}, and $\mu_2(G_h)>2K\mu_1(G_h)$ for all $h$.
Here and below $h=2/M$ with $M$ a positive integer. This choice
of $R$ is possible because $n>2$.

\begin{lemma}\label{lem:res}
One can orient the $L^2(G_h)$-normalized first positive eigenfunction
$u_h$ so that, for all sufficiently small $h$,
\begin{equation}\label{eq:res}
 |\mu_1(G_h)-\lambda|+\|u_h-v\|_{H^1(G_h)}
 \le C_R h^{1/2}.
\end{equation}
\end{lemma}
\begin{proof}
For $\psi\in H^1(G_h)$ integration on the ball and on the outer
part yields
\begin{align}
 \mathcal R_h(\psi)
 &:=
 \int_{G_h}(\nabla v\cdot\nabla\psi-\lambda v\psi)
 =v'(1+)\int_{\sph}(\theta-\mathbf1_{S_h})\psi(1,\omega)
            \dd\sigma .\label{eq:resid}
\end{align}
Indeed $v'(1-)=\theta v'(1+)$ and the radial function has zero
normal derivative on the conical walls. The traces from the two
pieces coincide on the opening $S_h$. The fixed-ball trace theorem \cite{McLean}
and \eqref{eq:tracecancel} give
$\|\mathcal R_h\|_{H^1(G_h)^*}\le C_R h^{1/2}$.
Also $\|v\|_{L^2(G_h)}^2=1+O_R(h^{1/2})$ by taking $\varphi=1$
in \eqref{eq:tracecancel}.

Let $\{e_{j,h}\}_{j\ge0}$ be an orthonormal Neumann basis,
$\lambda_{j,h}=\mu_j(G_h)$, and $c_j=(v,e_{j,h})_{L^2(G_h)}$.
With the usual form norm on $H^1$,
\begin{equation}\label{eq:spectralresid}
 \sum_{j\ge0}\frac{|\lambda_{j,h}-\lambda|^2}{1+\lambda_{j,h}}
 |c_j|^2=\|\mathcal R_h\|_{H^1(G_h)^*}^2\le C_R h.
\end{equation}
For $j\ne1$ the quotient
$|\lambda_{j,h}-\lambda|/(1+\lambda_{j,h})$ has a positive lower
bound depending only on $n,R$, including $j=0$ since $\lambda>0$.
Thus $\sum_{j\ne1}(1+\lambda_{j,h})|c_j|^2\le C_R h$. Orienting
$e_{1,h}$ so that $c_1>0$ gives $c_1=1+O_R(h^{1/2})$.
The term with $j=1$ in \eqref{eq:spectralresid} proves the eigenvalue
estimate and the remaining sum gives the eigenfunction estimate.
\end{proof}

\subsection{Uniform estimates on the changing domains}
\begin{lemma}\label{lem:sob}
For fixed $R$, the domains $G_h$ satisfy
\begin{equation}\label{eq:sob}
 \|w\|_{L^{2n/(n-2)}(G_h)}
 \le C_R\big(\|\nabla w\|_{L^2(G_h)}+\|w\|_{L^2(G_h)}\big)
\end{equation}
with $C_R$ independent of $h$.
\end{lemma}
\begin{proof}
Apply Sobolev embedding separately on $B_1$ and on the outer part.
For the latter we construct an extension into the full annulus.
The reference set $L$ in \eqref{eq:cell} is a fixed connected
Lipschitz domain once $\eta$ is fixed. Take a Sobolev extension
$E$ from $L$ to $Y$ bounded both on $L^2$ and on $H^1$,
as furnished by the Lipschitz extension theorem \cite{Stein}.
Replacing $Ew$ by $w_L+E(w-w_L)$ preserves the $L^2$ bound and gives
$\|\nabla Ew\|_2\le C_\eta\|\nabla w\|_2$ by Poincar\'e.
After scaling to every cell, both bounds are independent of $h$.
The extensions agree across cell faces, since they leave the functions
unchanged in the retained strips. Transferring them to the sphere
gives an operator $E_h$ bounded on $L^2$ and $H^1$ with the same
uniform bounds. Apply it to $w(r,\cdot)$ at each $r$. The $L^2$
bound implies that this extension commutes with weak radial
differentiation, by difference quotients on $(1,R)$. The angular
gradient estimate controls the remaining part of the energy. Sobolev
embedding on the fixed annulus proves \eqref{eq:sob}. No matching
of the two extensions across the missing part of $r=1$ is needed.
\end{proof}

\begin{lemma}\label{lem:moser}
If $w\in H^1(G_h)$ solves $-\Delta w=f$ with zero weak Neumann data
and $f\in L^\infty(G_h)$, then for $X\in\overline G_h$ and
$0<s\le1$,
\begin{equation}\label{eq:moser}
 \|w\|_{L^\infty(G_h\cap B_{s/2}(X))}
 \le C_R\left(s^{-n/2}\|w\|_{L^2(G_h\cap B_s(X))}
               +s^2\|f\|_\infty\right).
\end{equation}
Moreover $\|u_h\|_\infty\le C_R$.
\end{lemma}
\begin{proof}
For each fixed $h$ the eigenfunction is bounded and continuous by
the local reflection argument in Lemma~\ref{lem:continuity}. Only the uniform bound
needs proof. Write $D_s=G_h\cap B_s(X)$ and
$W=|w|+s^2\|f\|_\infty+\zeta$ with $\zeta>0$. For nonnegative tests
$\phi$ supported in the ambient ball the weak inequality is
$\int\nabla W\cdot\nabla\phi\le s^{-2}\int W\phi$.
This follows by approximating the absolute value by
$(w^2+\xi^2)^{1/2}$ and dropping the nonnegative second derivative
term. Use $\chi^2 W^{l-1}$, $l\ge2$, with truncation if necessary,
where $\chi$ equals one on $B_r$ and vanishes outside $B_t$,
$s/2\le r<t\le s$. Young's inequality gives
\[
 \int|\nabla(\chi W^{l/2})|^2
 \le C l^2\big((t-r)^{-2}+s^{-2}\big)\int_{D_t} W^l.
\]
For unbounded $W$ one may first use
$\chi^2 W\min(W,N)^{l-2}$ and the corresponding truncated power
in the left side, then pass to the limit. By \eqref{eq:sob}, for
$\kappa=n/(n-2)$,
\[
 \|W\|_{L^{l\kappa}(D_r)}
 \le \big(C_R l^2(t-r)^{-2}\big)^{1/l}\|W\|_{L^l(D_t)} .
\]
Use $l_j=2\kappa^j$, $t_j=s(1+2^{-j})/2$, $r=t_{j+1}$.
Since $\sum_j 2/l_j=n/2$, iteration and $\zeta\downarrow0$
give \eqref{eq:moser}. For the eigenfunction use
$W=|u_h|+\zeta$ directly, with right-hand side
$\mu_1(G_h)W$ in the subsolution inequality, and take $s=1$.
The eigenvalue bound and normalization give the uniform estimate.
\end{proof}

\begin{proposition}\label{prop:central}
For sufficiently small $h$, $u_h$ has a unique global maximum at
zero and this maximum is nondegenerate. In fact
\begin{equation}\label{eq:uniform}
 \|u_h-v\|_{C(\overline G_h)}\le C_R h^{1/(n+2)}.
\end{equation}
\end{proposition}
\begin{proof}
Apply \eqref{eq:moser} to $w=u_h-v(X)$, subtracting a constant.
By \eqref{eq:res}, the Lipschitz bound for $v$ and
Lemma~\ref{lem:moser},
\[
 |u_h(X)-v(X)|\le C_R(s^{-n/2}h^{1/2}+s+s^2).
\]
Continuity gives the same estimate on the boundary. Set
$s=h^{1/(n+2)}$. In $B_{1/2}$ the convergence is also in $C^2$ by
interior estimates for
$-\Delta(u_h-v)=\mu_1(G_h)(u_h-v)+(\mu_1(G_h)-\lambda)v$.
Since $v(0)>0$, simplicity and the signed permutation symmetries give
$u_h(QX)=u_h(X)$ for every signed permutation matrix $Q$ and small
$h$, since evaluation at zero excludes the negative sign.
In particular $\nabla u_h(0)=0$ and
$D^2u_h(0)=-\mu_1(G_h)u_h(0)I_n/n$.
Strict concavity on a fixed small ball follows from $C^2$ convergence.
Outside that ball the strictly decreasing profile \eqref{eq:decreasing}
has a fixed gap below $v(0)$, which persists by \eqref{eq:uniform}.
\end{proof}

\subsection{Preserving a nondegenerate maximum under approximation}

\begin{lemma}\label{lem:smoothing}
Let $G$ be a bounded Lipschitz domain, star-shaped about $0\in G$
and invariant under the group $\G$ of signed permutations. Suppose
$\mu_2(G)>K\mu_1(G)$ for $K>1$ and a first positive eigenfunction
has a unique nondegenerate maximum at $0$. There exists a
$\G$-invariant domain with real analytic boundary and the same
properties, with $X\cdot\nu(X)>0$ everywhere on its boundary.
\end{lemma}
\begin{proof}
We first record why both spectral properties persist under the
approximations below. In addition to the hypotheses of
Lemma~\ref{lem:continuity}, the maps converge uniformly to the
identity, fix $0$ and commute with $\G$. Eigenvalue convergence
preserves the strict ratio. On a fixed ball about zero contained in all
the images, the physical eigenfunctions converge uniformly by uniform
pullback convergence and uniform convergence of the inverses. Interior
estimates give $C^2$ convergence on a smaller ball. Simplicity and the
nonzero value at zero force invariance under $\G$. Hence the gradient
vanishes at zero, where the eigenfunctions retain a negative definite
Hessian. Strict concavity on a common neighborhood and the uniform
gap outside it preserve uniqueness. For the last assertion one can
use the gap of the limiting function outside a ball of half the radius,
since the inverse maps converge uniformly.

First we make the radial direction uniformly transverse to the boundary.
Radial contraction preserves $\overline G$, so
$X\cdot\nu(X)\ge0$ at differentiability points of its boundary. Choose a smooth vector field $W$
supported away from zero with $W\cdot\nu\ge c_1>0$ a.e.\ on the
boundary. Use outward vertical vectors in finitely many Lipschitz
graph charts and a smooth partition of unity. Replacing $W(X)$ by
$|\G|^{-1}\sum_{Q\in\G}Q^{-1}W(QX)$ retains this inequality and makes
the field equivariant. On a neighborhood of $\overline G$ put
\[
 V(X)=-\int_0^1 W(tX)t^{-2}\dd t,\qquad B_s(X)=X+sV(X).
\]
This integral vanishes near zero and defines a smooth field. Use a
radial cutoff outside a larger ball. Differentiating the radial integral
gives $V-DV\,X=W$ near $\overline G$. Consequently
\[
 (DB_s)^{-1}B_s(X)=X+s(DB_s)^{-1}W(X).
\]
For $s>0$ sufficiently small the right side has scalar product at least
$s c_1/2$ with $\nu(X)$. The maps $B_s$ are uniformly bi-Lipschitz
and tend to the identity in $C^1$. Transforming the normal by
$(DB_s)^{-T}$ yields $Z\cdot\nu_s(Z)\ge c_s>0$ a.e.\ on the new
boundary. Fix such an $s$ preserving the spectral properties.

We justify the radial parametrization of this Lipschitz boundary.
In a graph chart write a defining function
$g(Z)=Z_n-\varphi(Z')$ in local orthonormal coordinates, with $g<0$
inside. At a boundary point $P$ let $e=P/|P|$ in the original frame.
After shrinking the chart, $\nabla g\cdot e\ge c_2>0$ a.e.\
throughout it. Indeed the gradient is independent of the vertical
coordinate and the radial directions of nearby graph points are close
to $e$. The bound, with a smaller constant, holds for all directions
close to $e$. Mollifying $g$ locally and integrating on line segments
shows strict increase at a uniform rate on every such segment.
Thus each radial crossing goes from inside to outside. Boundedness
and inclusion of zero give exactly one crossing on every ray. Its
radius is locally Lipschitz in the direction, by the lower bound on
the rate of increase and the Lipschitz bound for $g$. This gives a
positive $\G$-invariant Lipschitz radial function $L$ on the sphere.

Approximate $L$ uniformly by positive real analytic $L_j$ with
uniformly bounded Lipschitz constants and
$\nabla_S L_j\to\nabla_S L$ a.e. To do so, first mollify in charts
with a smooth partition of unity, then approximate each resulting
smooth function in $C^1$ to within $1/j$ by a finite spherical
harmonic sum. Such sums converge in $C^1$ for smooth functions by
the spectral expansion in high Sobolev norms. Average over $\G$.
The maps
\[
 r\omega\longmapsto r\frac{L_j(\omega)}{L(\omega)}\omega
\]
fix zero, are uniformly bi-Lipschitz and have derivatives approaching
$I$ a.e. The first paragraph applies again. A radial graph with radius
$L_j$ is real analytic and has
$X\cdot\nu=L_j^2/(L_j^2+|\nabla_S L_j|^2)^{1/2}>0$.

To obtain a smooth diffeomorphism from the closed unit ball onto the
closure of this domain, fix $0<c<\min L_j$ and choose a smooth
nondecreasing $\zeta:[0,1]\to[0,1]$ equal to zero near $0$ and one
near $1$. Set
\[
 \rho(r,\omega)=r\big[c+\zeta(r)(L_j(\omega)-c)\big],\qquad
 F(r\omega)=\rho(r,\omega)\omega .
\]
Near the origin $F(X)=cX$. On each ray $\partial_r\rho\ge c$ and
$\rho(1,\omega)=L_j(\omega)$. Thus $F$ is bijective, and for $r>0$
its Jacobian $(\rho/r)^{n-1}\partial_r\rho$ is positive up to the
boundary. The inverse function theorem gives a smooth inverse.
\end{proof}

\begin{proof}[Proof of Theorem~\ref{thm:neg}\textup{(ii)}]
First take $R$ as above and then $M$ sufficiently large for
Proposition~\ref{prop:central}. Apply Lemma~\ref{lem:smoothing} to
$G_h$. The Hessian at zero commutes with all sign changes and
permutations, so it is scalar. Taking its trace proves
\eqref{eq:strictgap}.
\end{proof}

\section{A transfer theorem for thin domains}\label{sec:transfer}

The closed tubes of Sections~\ref{sec:geom} and~\ref{sec:profile}
have a limiting mode with two critical sections. We now consider
a base with boundary. If the limiting gradient never vanishes in
the interior of the base, then control of the first two base
derivatives suffices under a boundary condition made precise below.
This allows much less regular transverse sections.

Let $B\subset\R^k$ be a bounded connected smooth domain, allowing an
interval for $k=1$. Let $F\subset\R^q$ be a bounded connected Lipschitz
domain, $q\ge1$, and $n=k+q$. We first treat the layers
\begin{equation}\label{eq:flatmap}
 \Psi_\eps(x,y)=(x,\eps T_x(y)),\quad
 P=B\times F,\quad G_\eps=\Psi_\eps(P).
\end{equation}
Here $(x,y)\mapsto T_x(y)$ is smooth on a neighborhood of
$\overline B\times\overline F$, each $T_x$ is a diffeomorphism on a
neighborhood of $\overline F$, and $T_x$ is independent of $x$ on
each component of a fixed collar of $\partial B$. Sections can move,
rotate or change shape in the interior. We also admit the curved
parametrization in Theorem~\ref{thm:tubeintro} when $k=1$. The normal
tubular neighborhood of a smooth extension of the embedded arc gives
injectivity for small $\eps$. All maps are smooth and nonsingular on
the closure for each such $\eps$.

Let $J(x,y)=|\det D_yT_x(y)|$ and let
\[
 a(x)=\int_F J(x,y)\dd y=|T_x(F)|.
\]
Define $\lambda_*$ and $E_*$ to be the first positive eigenvalue and
its eigenspace in $L^2(B,a\dd x)$ for
\begin{equation}\label{eq:effective}
 -\Div(a\nabla v)=\lambda a v\quad\text{in }B,\qquad
 \partial_\nu v=0\quad\text{on }\partial B.
\end{equation}
Smoothness and positivity of $a$ give smooth eigenfunctions up to the
boundary. At $b\in\partial B$ write
$v_{\nu\nu}(b)=D^2v(b)[\nu(b),\nu(b)]$.

Let $d=\dim E_*$. Denote by $S_\eps$ the span of the first $d$
positive Neumann modes on $G_\eps$, ordered with multiplicity.
Lemma~\ref{lem:spec} below shows that for small $\eps$ this group
is separated from the remaining eigenvalues. We use the scaled norm
$\|u\|_\eps^2=\eps^{-q}\int_{G_\eps}u^2$ and write
$U=u\circ\Psi_\eps$. For $W\in L^2(P)$ define
\[
 mW(x)=a(x)^{-1}\int_F J(x,y)W(x,y)\dd y,\qquad
 \Pi W=\mathcal P_*(mW),
\]
where $\mathcal P_*$ is the orthogonal projection onto $E_*$ in
$L^2(B,a\dd x)$. The lifted function $\Pi W$ is independent of $y$.

\begin{theorem}[Estimates for the first group of modes]\label{thm:transfer}
For the two geometries above there exist $C,\eps_0>0$ such that
for $0<\eps<\eps_0$ and all $u\in S_\eps$,
\begin{equation}\label{eq:approx}
 \max_{|\alpha|\le2}\,
 \sup_{\overline B\times\overline F}
 |\partial_x^\alpha(U-\Pi U)|\le C\eps\|u\|_\eps .
\end{equation}
The base derivatives in this formula extend continuously to the
closed product. The map $u\mapsto\Pi U$ is an isomorphism from $S_\eps$ onto $E_*$.

Suppose in addition that every nonzero $v\in E_*$ satisfies
\begin{align}
 &\nabla v(x)\ne0 &&(x\in B),\label{intcond}\\
 &v_{\nu\nu}(b)\ne0 &&(b\in\partial B,\ \nabla v(b)=0).\label{normcond}
\end{align}
Possibly reducing $\eps_0$, there is $c>0$ such that
\begin{equation}\label{eq:quant}
 |\nabla_x U(x,y)|\ge c\|u\|_\eps\,\dist(x,\partial B)
 \qquad((x,y)\in B\times\overline F,\ u\in S_\eps).
\end{equation}
Every nonzero member of $S_\eps$ has no interior critical point, and
all its global extrema lie in $\Psi_\eps(\partial B\times\overline F)$.
\end{theorem}

The norm in \eqref{eq:approx} involves only base derivatives.
The transverse gradient of $U$ may be unbounded at reentrant corners
of $F$. Condition \eqref{normcond} controls the base derivative that
vanishes on $\partial B$ by the Neumann condition. When $a$ is
constant the operator in \eqref{eq:effective} is the ordinary
Neumann Laplacian on the base.

\subsection{Rescaled forms and spectral convergence}
Write $D_\eps U=(\nabla_x U,\eps^{-1}\nabla_y U)$ as a column and set
\[
 M_\eps=(D_x\Psi_\eps,\eps^{-1}D_y\Psi_\eps),\quad
 J_\eps=|\det M_\eps|,\quad
 A_\eps=J_\eps M_\eps^{-1}M_\eps^{-T}.
\]
For a single eigenfunction $u$ with $\|u\|_\eps=1$ the pullback
$U=u\circ\Psi_\eps$ solves
\begin{equation}\label{eq:form}
 \int_P A_\eps D_\eps U\cdot D_\eps\phi
 =\lambda_\eps\int_P J_\eps U\phi
 \quad(\phi\in H^1(P)),\qquad \int_P J_\eps U^2=1.
\end{equation}
The factor $\eps^q$ has been divided out. For the flat map
$M_\eps=\left(\begin{smallmatrix} I&0\\
\eps D_x T_x&D_yT_x\end{smallmatrix}\right)$. For a curved tube its
columns are $\gamma'+\eps\partial_s(E T_s)$ and $E D_yT_s$.
In both cases $J_\eps\to J$ and
\[
 A_\eps\longrightarrow A_0
 =J\,\diag\!\left(I_k,(D_yT_x)^{-1}(D_yT_x)^{-T}\right).
\]
The errors in these two limits are $O(\eps)$ uniformly with
every fixed number of base derivatives, by the displayed matrices
and smoothness on the compact parameter set.
The matrices are uniformly elliptic and the densities have fixed
positive upper and lower bounds. In the collar the physical domain is
locally an exact product after a rigid motion.

\begin{lemma}\label{lem:spec}
Each eigenvalue with fixed index for \eqref{eq:form}, with zero included
and multiplicities counted, converges to its counterpart for
\eqref{eq:effective}. From any sequence of normalized eigenfunctions in $S_\eps$ with $\eps\downarrow0$ one can extract a subsequence such that
$U_\eps\to v(x)$ strongly in $L^2(P)$ for some $v\in E_*$ with
$\int_B a v^2=1$.
\end{lemma}
\begin{proof}
Lift finite-dimensional spaces of base eigenfunctions as functions
independent of $y$. Their Rayleigh quotients converge uniformly on the
unit sphere, giving the upper bounds. For the first finitely many
normalized modes the energy estimate gives
\[
 \|U_\eps\|_2+\|\nabla_x U_\eps\|_2+
 \eps^{-1}\|\nabla_yU_\eps\|_2\le C.
\]
Rellich compactness on $P$ gives strong $L^2$ limits independent of $y$
since $F$ is connected. The limits are orthonormal for the weight $a$.
Testing \eqref{eq:form} with $\phi(x)$ gives the limiting equation
\eqref{eq:effective}, since the off-diagonal block is $O(\eps)$ and
the scaled transverse derivative is bounded in $L^2$. Min--max gives the matching lower bounds.
\end{proof}

\subsection{The equation for the section average}
We first prove \eqref{eq:approx} for a single normalized eigenfunction
with $\lambda_\eps\to\lambda_*$. The estimates are uniform for any
choice of mode among the first $d$ positive eigenvalues. Write
$U_\eps=u_\eps\circ\Psi_\eps$, $m_\eps=m U_\eps$ and
$v_\eps=\mathcal P_*m_\eps$. Denote by $[\cdot]_x$
the first $k$ components of a vector in $\R^{k+q}$.

\begin{lemma}\label{lem:avg}
For all sufficiently small $\eps$,
\begin{equation}\label{eq:avg}
 |\lambda_\eps-\lambda_*|+
 \|m_\eps-v_\eps\|_{H^1(B)}
 +\|U_\eps-m_\eps\|_{L^2(P)}\le C\eps .
\end{equation}
In addition $m_\eps$ satisfies the weak equation
\begin{equation}\label{eq:avgweak}
 \int_B a(\nabla m_\eps\cdot\nabla\phi-\lambda_\eps m_\eps\phi)
 =\int_B (L_\eps\cdot\nabla\phi+f_\eps\phi),
 \qquad \phi\in H^1(B),
\end{equation}
where $\|L_\eps\|_2+\|f_\eps\|_2\le C\eps$ and both data vanish
in the product collar.
\end{lemma}
\begin{proof}
The weighted Poincar\'e inequality on each section and the energy
bound give $\|U_\eps-m_\eps\|_2\le C\|\nabla_yU_\eps\|_2\le C\eps$.
Since $J$ is positive and smooth, differentiation under the integral
shows that $\|m_\eps\|_{H^1(B)}\le C$ and
\[
 a\nabla m_\eps=\int_F
 \big(J\nabla_x U_\eps+(U_\eps-m_\eps)\nabla_x J\big)\dd y.
\]
Testing \eqref{eq:form} with $\phi(x)$ proves \eqref{eq:avgweak}
with
\begin{align}
 L_\eps&=\int_F\Big([(A_0-A_\eps)D_\eps U_\eps]_x
             +(U_\eps-m_\eps)\nabla_x J\Big)\dd y,\label{eq:defL}\\
 f_\eps&=\lambda_\eps\int_F(J_\eps-J)U_\eps\dd y.\label{eq:deff}
\end{align}
The coefficient differences are $O(\eps)$ and both differences
and $\nabla_x J$ vanish in the collar. This proves the bounds.

On $E_*^\perp$ the operator of \eqref{eq:effective} shifted by
$\lambda_\eps$ has a uniformly bounded inverse from the dual of
the form space to the form space. Indeed, for the eigenvalues
$\lambda_j\ne\lambda_*$ of the base problem,
$(1+\lambda_j)/|\lambda_j-\lambda_\eps|$ is uniformly bounded.
In a weighted orthonormal eigenbasis apply this estimate to
\eqref{eq:avgweak}, as in \eqref{eq:spectralresid}, to obtain
$\|m_\eps-v_\eps\|_{H^1(B)}\le C\eps$.
The normalization, $J_\eps=J+O(\eps)$ and the transverse estimate imply
$\|v_\eps\|_{L^2(B,a\dd x)}=1+O(\eps)$. Testing \eqref{eq:avgweak}
with $v_\eps$ yields the eigenvalue bound.
\end{proof}

\section{Uniform control of the base derivatives}\label{sec:reg}
We prove the pointwise estimates of Theorem~\ref{thm:transfer} in
two regions. In the interior of the base, rescaling restores uniform
ellipticity. In a collar of the boundary, all nonconstant transverse
modes satisfy equations with a large positive potential.

\subsection{Interior base estimates, including the fiber boundary}
For every open $B'\Subset B$ and integer $r\ge0$,
\begin{equation}\label{eq:energyH}
 \sum_{|\alpha|\le r}\big(
 \|\partial_x^\alpha U_\eps\|_{L^2(B'\times F)}
 +\|D_\eps\partial_x^\alpha U_\eps\|_{L^2(B'\times F)}\big)\le C_{B',r}.
\end{equation}
Here and below constants may depend on the fixed geometry but are
independent of small $\eps$. To prove this, start with the energy bound for $r=0$. For the induction write $W_\alpha=\partial_x^\alpha
U_\eps$. Its differentiated equation for tests supported away from
$\partial B$ is
\begin{align}
 \int A_\eps D_\eps W_\alpha\cdot D_\eps\phi
 &=\lambda_\eps\sum_{\beta\le\alpha}\binom{\alpha}{\beta}
 \int (\partial_x^\beta J_\eps) W_{\alpha-\beta}\phi \notag\\
 &\quad-\sum_{0<|\beta|,\ \beta\le\alpha}\binom{\alpha}{\beta}
 \int(\partial_x^\beta A_\eps)D_\eps W_{\alpha-\beta}
 \cdot D_\eps\phi .\label{eq:diff}
\end{align}
All integrals are on the product and the test need not vanish on
$\partial F$. For $|\alpha|=r-1$, take a base difference quotient
$\delta_h$ in this equation. The leading matrix is a translate of
$A_\eps$. Every other flux involves a bounded coefficient difference
quotient times $D_\eps W_\gamma$, $|\gamma|\le r-1$, or a difference
quotient of $D_\eps W_\gamma$, $|\gamma|\le r-2$. The latter is
controlled by the estimates of order $r-1$ on a slightly larger set.
Also $\|\delta_h W_\alpha\|_2\le C$ by the base gradient estimate
at order $r-1$, which bounds the mass terms as well.
Testing with $\chi(x)^2\delta_h W_\alpha$, ellipticity and Young's
inequality give
\[
 \|\chi D_\eps\delta_h W_\alpha\|_2^2
 \le C\left(1+\|\delta_h W_\alpha\|_{L^2(\mathrm{supp}\,\chi\times F)}^2\right).
\]
The derivative of $\chi$ costs no inverse power of $\eps$. Passage to
the limit in $h$ proves the induction and \eqref{eq:diff}.

For each fixed $r$ and $B'\Subset B$ we also have
\begin{equation}\label{eq:fluct}
 \sum_{|\alpha|\le r}
 \|\partial_x^\alpha(U_\eps-m_\eps)\|_{L^2(B'\times F)}
 \le C_{B',r}\eps .
\end{equation}
To see this, first use the unweighted mean
$\bar U_\eps=|F|^{-1}\int_F U_\eps\dd y$. It commutes with
base derivatives, so the estimate for $U_\eps-\bar U_\eps$ follows
from \eqref{eq:energyH} and Poincar\'e in $y$. Apply derivatives
to $m_\eps-\bar U_\eps=m(U_\eps-\bar U_\eps)$ to conclude.

It follows from \eqref{eq:defL}--\eqref{eq:deff},
\eqref{eq:energyH} and \eqref{eq:fluct} that for every fixed $r$,
\[
 \|L_\eps\|_{H^r(B)}+\|f_\eps\|_{H^r(B)}\le C_r\eps.
\]
Indeed all coefficient differences are $O(\eps)$ with their base
derivatives, and the data are supported away from the boundary.
The difference $m_\eps-v_\eps$ solves
\[
 -\Div(a\nabla(m_\eps-v_\eps))-\lambda_\eps a(m_\eps-v_\eps)
 =-\Div L_\eps+f_\eps+(\lambda_\eps-\lambda_*)a v_\eps
\]
with zero Neumann data. The functions $v_\eps$ are bounded in every
fixed smooth norm by finite dimensionality. Global elliptic regularity
on the smooth base, the $L^2$ bound in \eqref{eq:avg}, and Sobolev
embedding now give
\begin{equation}\label{eq:smoothmean}
 \|m_\eps-v_\eps\|_{C^r(\overline B)}\le C_r\eps
 \qquad\text{for every fixed integer }r\ge0 .
\end{equation}
This estimate also holds for an interval, by the same equation.

Apply vector-valued Sobolev embedding in $x$ to \eqref{eq:fluct} at
order greater than $2+k/2$. For every compact $K\Subset B$ and
$|\alpha|\le2$ we obtain
\begin{equation}\label{eq:strongfiber}
 \sup_{x\in K}
 \|W_\alpha(x,\cdot)-\partial_x^\alpha m_\eps(x)\|_{L^2(F)}
 \le C_K\eps.
\end{equation}
To upgrade this estimate to the supremum norm in $y$, we need a local
estimate that survives a Lipschitz change of variables.

\subsection{A local estimate and the rescaled equations}
\begin{lemma}[Local divergence equations]\label{lem:decay}
In a ball in $\R^N$, let $M$ be a bounded uniformly elliptic symmetric
matrix. Suppose a finite family of real $H^1$ functions $h_i$, ordered
by increasing index, has bounded $L^2$ norms and satisfies
\[
 \int M\nabla h_i\cdot\nabla\phi
 =\sum_{j<i}\int M_{ij}\nabla h_j\cdot\nabla\phi
 \qquad(\phi\in C^\infty_c),
\]
where the matrices $M_{ij}$ are uniformly bounded. Then on smaller
concentric balls all $h_i$ have a common positive H\"older exponent and
uniform H\"older bounds depending only on the stated bounds, dimensions,
number of functions and radii.
\end{lemma}
\begin{proof}
Caccioppoli's inequality with cutoffs on finitely many nested balls
bounds the local $L^2$ gradient norms inductively. For a homogeneous
solution $w$ the De Giorgi--Nash estimate, Caccioppoli and Poincar\'e
give, for some $\alpha_0\in(0,1)$,
\[
 \int_{B_\rho}|\nabla w|^2
 \le C(\rho/R)^{N-2+2\alpha_0}\int_{B_R}|\nabla w|^2
 \qquad (0<\rho\le R/2).
\]
Indeed on $B_{2\rho}$ for $\rho\le R/4$ the oscillation is bounded by
$C(\rho/R)^{\alpha_0}R^{1-N/2}\|\nabla w\|_{L^2(B_R)}$. For larger
ratios the energy bound is immediate by inclusion. This starts the induction. Suppose that
$\int_{B_R}|\nabla h_j|^2\le C R^{N-2+2\beta}$ for $j<i$ on interior
balls. Compare $h_i$ to the homogeneous solution $w$ with the same
Dirichlet trace on $B_R$. Testing by $h_i-w$ gives
$\int_{B_R}|\nabla(h_i-w)|^2\le C R^{N-2+2\beta}$. Hence, with
$\Phi(r)=\int_{B_r}|\nabla h_i|^2$,
\[
 \Phi(\rho)\le C(\rho/R)^{N-2+2\alpha_0}\Phi(R)
                +C R^{N-2+2\beta}.
\]
For $0<\beta'<\min(\alpha_0,\beta)$ choose a fixed small ratio $\theta$
so that $C\theta^{N-2+2\alpha_0}\le\frac12\theta^{N-2+2\beta'}$.
Iteration gives $\Phi(r)\le C r^{N-2+2\beta'}$ on a smaller ball,
uniformly in the center. Poincar\'e and the Campanato characterization
of H\"older continuity complete the finite induction \cite{Giaquinta}.
\end{proof}

For any $x_0\in K$, rescale $x=x_0+\eps\xi$ on $|\xi|<2$ and introduce
a further variable $t\in(-2,2)$. Set
\[
 h_\alpha(\xi,y,t)=
 e^{\eps\sqrt{\lambda_\eps}t}W_\alpha(x_0+\eps\xi,y),
 \qquad |\alpha|\le2.
\]

For $h_0$ the lifted equation is homogeneous with
matrix $\mathcal M=\diag(A_\eps,J_\eps)$ evaluated at $(x_0+\eps\xi,y)$.
In fact the rescaled equation has right-hand side
$\eps^2\lambda_\eps J_\eps U_\eps$, canceled by the $t$-derivative.
By \eqref{eq:diff} the equations for $h_\alpha$ are
\[
 \int\mathcal M\nabla h_\alpha\cdot\nabla\phi
 =-\sum_{0<|\beta|,\ \beta\le\alpha}
 \binom{\alpha}{\beta}\int
 (\partial_x^\beta\mathcal M)\nabla h_{\alpha-\beta}\cdot\nabla\phi.
\]
The derivatives here are in the original base variables, before
evaluation. All such matrices are uniformly bounded. Each equation includes its natural conormal data on the fiber side.
For the $t$-component of each flux on the right, integration by parts
gives
\[
 -\int(\partial_x^\beta J_\eps)\,\partial_t h_{\alpha-\beta}\,
              \partial_t\phi
 =\eps^2\lambda_\eps\int(\partial_x^\beta J_\eps)\,
                 h_{\alpha-\beta}\phi .
\]
This recovers the differentiated mass term in \eqref{eq:diff} with
the same sign and scaling.

The key point for the rate is that the equations involve only
gradients of the $h_\alpha$. We may therefore subtract different
constants from different components. Put
$c_\alpha=\partial_x^\alpha m_\eps(x_0)$. By
\eqref{eq:strongfiber}, \eqref{eq:smoothmean} and
$|e^{\eps\sqrt{\lambda_\eps}t}-1|\le C\eps$ for $|t|\le2$,
\[
 \|h_\alpha-c_\alpha\|_{L^2(B_2^k\times F\times(-2,2))}
 \le C_K\eps,\qquad |\alpha|\le2.
\]
Here $B_2^k$ is the radius-two ball in the rescaled base variables.
Take an interior compact set slightly larger than $K$ in
\eqref{eq:strongfiber} so that the estimate holds for all rescaled
points. Flatten the fixed boundary charts of $F$ and reflect as in
Lemma~\ref{lem:continuity}. Since the test functions in
\eqref{eq:diff} can meet $\partial F$, both sides transform by the
same weak reflection rule. All matrices retain uniform bounds and
the principal matrix remains uniformly elliptic. Apply
Lemma~\ref{lem:decay} to $(h_\alpha-c_\alpha)/\eps$ in increasing
order of $|\alpha|$. A finite cover at $\xi=t=0$ gives
\[
 \sup_{x_0\in K}\sup_{y\in\overline F}
 |W_\alpha(x_0,y)-\partial_x^\alpha m_\eps(x_0)|\le C_K\eps .
\]
For fixed $\eps$ we use the continuous representatives supplied by
the same lemma. They agree with classical base derivatives also on
the fiber boundary, by integrating along base segments for interior
$y$ and passing to the continuous limit. Together with
\eqref{eq:smoothmean} this proves \eqref{eq:approx} on
$K\times\overline F$ for an individual mode.

\subsection{A product collar at the boundary of the base}
On one collar component $C$ take $z=T_x(y)$, which is independent
of $x$ there, and write $F_0=T_x(F)$. Denote the solution in these
variables by $\widetilde U_\eps$. It satisfies
\[
 -\Delta_x\widetilde U_\eps-\eps^{-2}\Delta_z\widetilde U_\eps
 =\lambda_\eps\widetilde U_\eps
\]
with Neumann conditions on the actual boundary portions. Let
$\{e_j\}_{j\ge0}$ be an orthonormal Neumann basis of $F_0$ with
eigenvalues $0=\rho_0<\rho_1\le\cdots$ and $e_0=|F_0|^{-1/2}$.
Testing with $\chi(x)e_j(z)$ shows that the coefficients
$g_j(x)=\int_{F_0}\widetilde U_\eps(x,z)e_j(z)\dd z$ satisfy
\begin{equation}\label{eq:collar}
 -\Delta_x g_j+(\rho_j/\eps^2-\lambda_\eps)g_j=0
 \quad\text{in } C,\qquad \partial_\nu g_j=0
 \quad\text{on }\partial C\cap\partial B.
\end{equation}
No condition is used at the artificial inner boundary.
The constant mode $g_0e_0=m_\eps$ is exactly the average used in
\eqref{eq:smoothmean}, since the change of fiber variables has
Jacobian $J$. It remains to estimate the other modes.

For $j\ge1$ let $b_j=\rho_j/\eps^2-\lambda_\eps\ge\rho_j/(2\eps^2)
\ge1$ for small $\eps$. Testing \eqref{eq:collar} by $\chi^2 g_j$ with
a base cutoff equal to one on a narrower collar $C'$ gives
\[
 \|\nabla g_j\|_{L^2(C')}^2+b_j\|g_j\|_{L^2(C')}^2
 \le C_{C',C}\|g_j\|_{L^2(C)}^2.
\]
Iterating on nested collars gains any power of $b_j^{-1/2}$.
Local Neumann estimates on a further smaller collar bound the $H^s$
norm by $C_s(1+b_j)^s$ times the preceding $L^2$ norm. This follows
by repeatedly using $\Delta g_j=b_jg_j$ in the local $H^{r+2}$
estimate with right-hand side in $H^r$. Taking $s>k/2+2$ and
absorbing these powers by additional iterations yields, for every
integer $M>0$ on a fixed narrower collar $C_0$,
\[
 \|g_j\|_{C^2(\overline C_0)}
 \le C_M(\eps^2/\rho_j)^M\|g_j\|_{L^2(C)}.
\]
We use the following polynomial bounds on the fixed Lipschitz fiber.
\[
 \|e_j\|_\infty\le C(1+\rho_j)^{q/4},
 \qquad 1+\rho_j\ge c(1+j)^{2/q}.
\]
For the first bound, lift $e_j$ to $e^{\sqrt{\rho_j}t}e_j$ and use the
local boundedness estimate after reflection on balls of radius
$c(1+\rho_j)^{-1/2}$. The $L^2$ norm in the new variable contributes
the square root of this radius. For the second, extend $H^1(F_0)$
boundedly to a fixed enclosing cube. On the span of the first $j+1$
modes the extended Rayleigh quotients are bounded by $C(1+\rho_j)$,
since extension does not decrease the $L^2$ norm. Apply min--max and
the explicit Neumann spectrum of the cube.

Choose an integer $M>q/2$. Since $\rho_1>0$, the preceding spectral
bound gives
$\rho_j^{-2M}(1+\rho_j)^{q/2}\le C_M(1+j)^{1-4M/q}$ for $j\ge1$.
The exponent is strictly below $-1$. Cauchy--Schwarz and Parseval
therefore give
\begin{align*}
 \sum_{j\ge1}\|g_j\|_{C^2(\overline C_0)}\|e_j\|_\infty
 &\le C_M\eps^{2M}
 \left(\sum_{j\ge1}\rho_j^{-2M}(1+\rho_j)^{q/2}\right)^{1/2}
 \|\widetilde U_\eps\|_{L^2(C\times F_0)}
 =O(\eps^{2M}).
\end{align*}

The series and its base derivatives converge uniformly. Every term
has vanishing outer normal derivative at the boundary of $B$.
Consequently the collar estimate and the interior estimate yield
\eqref{eq:approx} for a normalized eigenfunction, and
\begin{equation}\label{eq:normal}
 \partial_{\nu_x}U=0\qquad\text{on }\partial B\times\overline F.
\end{equation}

\subsection{The full group of modes and the boundary estimate}
\begin{proof}[Proof of Theorem~\ref{thm:transfer}]
Choose an orthonormal basis of eigenfunctions in $S_\eps$ for the
scaled inner product. The estimate \eqref{eq:approx} on the basis
extends to any linear combination by Cauchy--Schwarz, with at most
a factor $\sqrt d$. The same extension holds for \eqref{eq:normal}.
For $\|u\|_\eps=1$, the triangle inequality in the weighted norm and
$J_\eps=J+O(\eps)$ give
\[
 \left|\|\Pi U\|_{L^2(B,a\dd x)}-1\right|\le C\eps .
\]
Thus $u\mapsto\Pi U$ is injective and hence bijective by equality
of dimensions.

Suppose \eqref{eq:quant} fails. Choose $\eps_j\downarrow0$, normalized
$u_j\in S_{\eps_j}$ and $(x_j,y_j)\in B\times\overline F$ with
$|\nabla_x U_j(x_j,y_j)|/d_j\to0$, $d_j=\dist(x_j,\partial B)$.
Pass to a subsequence so that $x_j\to b\in\overline B$ and
$\Pi U_j\to v$ in $C^2(\overline B)$ for a unit $v\in E_*$.
By \eqref{eq:approx}, $\nabla v(b)=0$. Assumption \eqref{intcond}
forces $b\in\partial B$. Write $x_j=b_j-d_j\nu_j$ for a nearest
boundary point $b_j$ and $\nu_j=\nu(b_j)$. Using \eqref{eq:normal},
\[
 \frac{\nu_j\cdot\nabla_x U_j(x_j,y_j)}{d_j}
 =-\int_0^1D_x^2U_j(b_j-td_j\nu_j,y_j)[\nu_j,\nu_j]\dd t
 \longrightarrow-v_{\nu\nu}(b)\ne0
\]
by \eqref{normcond}. This contradiction proves \eqref{eq:quant}.
At interior points,
$\nabla_x U=(D_x\Psi_\eps)^T(\nabla u)\circ\Psi_\eps$, so the physical
gradient cannot vanish. A maximum or minimum at a point with $x\in B$
would force all base derivatives to vanish by varying $x$ alone, even
when $y\in\partial F$. This proves the assertion on extrema.
\end{proof}

\section{Tubes, layers and perturbations of the ball}\label{sec:apps}
\subsection{Curved tubes with nonconstant area}
\begin{proof}[Proof of Theorem~\ref{thm:tubeintro}]
Here $a(s)=|T_s(F)|>0$ and \eqref{eq:effective} becomes
\[
 -(a v')'=\lambda_* a v,\qquad v'(0)=v'(L)=0.
\]
The Neumann initial condition and uniqueness for the ODE give
simplicity. The first positive mode has a zero in $(0,L)$ because
its weighted mean vanishes. Three nodal intervals would yield a
nonzero mean-zero combination supported on just two intervals attaining
the minimum quotient. It would solve the ODE and vanish on an interval,
contrary to uniqueness. Every zero is simple by the same uniqueness, so there is exactly one.
Orient the normalized mode by $v(0)>0$. Then
\[
 a(s)v'(s)=-\lambda_*\int_0^s a(t)v(t)\dd t
            =\lambda_*\int_s^L a(t)v(t)\dd t<0
 \qquad(0<s<L).
\]
Use the left integral up to the zero and the right one thereafter.
Also $v''(0)=-\lambda_*v(0)<0$ and
$v''(L)=-\lambda_*v(L)>0$. Thus both hypotheses of
Theorem~\ref{thm:transfer} hold. Lemma~\ref{lem:spec} gives simplicity
for small $\eps$ by convergence of the two successive positive
eigenvalues. With the orientation determined by positive weighted
inner product with $v$, we have $\Pi U_\eps\to v$.
Consequently \eqref{eq:approx} gives the negative sign at
$s=L/2$ uniformly in $y$. The lower bound \eqref{eq:quant} prevents
a sign change on any fiber path $s\mapsto\Psi_\eps(s,y)$, proving
\eqref{tubeineq} and the assertion about the caps.
\end{proof}

\begin{example}[A nonconvex three-dimensional tube]
Take the L-shaped section
$F=(-1,1)^2\setminus([0,1]\times[0,1])$. Let
$\chi\in C^\infty_c(0,1)$ be nonzero with $0\le\chi\le1$.
On a smooth unit-speed embedded arc of length one, straight at both
ends, take
\[
 T_s(y)=(1+\tfrac14\chi(s))R_{\pi\chi(s)/3}y,
\]
where $R_\theta$ is planar rotation in the normal frame. The area is
$|F|(1+\chi/4)^2$. Reentrant cross-sections persist, and the tube
need not have a reflection symmetry. All sufficiently thin members
satisfy \eqref{tubeineq}. The smallness threshold depends on the arc, frame, deformation and section.
\end{example}

\subsection{Layers over a planar domain and over a ball}
\begin{corollary}[An additional test on the planar boundary]\label{cor:plane}
Let $B$ be a smooth bounded simply connected planar domain, and take
\eqref{eq:flatmap} with $a$ constant and the product collar as above.
For $v\in V_1(B)$ let $h$ be its restriction to the boundary in
arclength coordinates. Suppose that for every nonzero such $v$,
\[
 h'(\sigma)=0\ \Longrightarrow\
 h''(\sigma)+\mu_1(B)h(\sigma)\ne0.
\]
Then \eqref{eq:quant}, \eqref{nc} and \eqref{sh} hold on $G_\eps$ for
all sufficiently small $\eps$.
\end{corollary}
\begin{proof}
The planar theorem of \cite{DJYZ} supplies \eqref{intcond}. The Neumann condition gives
$h''=D^2v[\tau,\tau]$ because the acceleration of the arclength
parametrization is normal. Thus
$v_{\nu\nu}=-\mu_1(B)h-h''$ and $h'=0$ is equivalent to $\nabla v=0$
on the boundary. Apply Theorem~\ref{thm:transfer}.
\end{proof}

\begin{corollary}[Layers over a ball]\label{cor:ball}
Let $B$ be the unit ball of $\R^k$, $k\ge2$, with the geometry of
\eqref{eq:flatmap} and its collar condition. If $a$ is constant, then $d=\dim E_*=k$
and, for all sufficiently small $\eps$, \eqref{eq:quant} holds on
the span of the first $k$ positive modes of $G_\eps$. Every nonzero
function in this span satisfies \eqref{nc} and \eqref{sh}.

Fix $0<\alpha<1$. There is a $\delta=\delta(k,\alpha)>0$ such that if
\[
 \|a/\bar a-1\|_{C^{1,\alpha}(\overline B)}<\delta,\qquad
 \bar a=|B|^{-1}\int_B a,
\]
then, for each such geometry and all sufficiently small $\eps$, the
same conclusions hold on $S_\eps$. Here $d$ is the multiplicity of
the first positive eigenvalue of the weighted problem
\eqref{eq:effective} and can be smaller than $k$. In particular the
conclusions hold on $V_1(G_\eps)$.
\end{corollary}
\begin{proof}
For a constant weight the entire first positive eigenspace consists of
the functions
\[
 v(x)=g(r)\,p\cdot\theta,\quad r=|x|,\quad \theta=x/r,\quad p\in\R^k.
\]
Here $g>0$ on $(0,1]$, $g(r)=c r+O(r^3)$ with $c>0$, and
\begin{equation}\label{eq:ballode}
 (r^{k-1}g')'=\big((k-1)/r^2-\mu_1(B)\big)r^{k-1}g,\qquad g'(1)=0.
\end{equation}
For completeness, separation into spherical harmonics gives the
angular coefficient $\ell(\ell+k-2)$ in the radial quotient. Among
$\ell\ge1$ the lowest quotient occurs strictly at $\ell=1$, by comparison
of the centrifugal terms. Its first profile may be taken positive by
the one-dimensional variational principle and ODE uniqueness, with
the stated regular expansion at zero. A nonconstant radial Neumann mode
has derivative solving the degree-one equation with a Dirichlet
condition at $1$. Its eigenvalue is strictly above the first degree-one
Neumann quotient, since equality would impose both value and derivative
zero at $1$ on that derivative. This proves the asserted description.

Integrating \eqref{eq:ballode} shows $\mu_1(B)>k-1$. The right-hand side
changes sign exactly once from positive to negative and $r^{k-1}g'$
vanishes at both endpoints. Thus $g'>0$ on $(0,1)$ and
$g''(1)=(k-1-\mu_1(B))g(1)<0$. For $p\ne0$,
\[
 |\nabla v|^2=g'(r)^2(p\cdot\theta)^2+
 \frac{g(r)^2}{r^2}\big(|p|^2-(p\cdot\theta)^2\big)>0
 \quad (0<r<1).
\]
At zero $\nabla v=cp$. The only boundary critical points are
$\pm p/|p|$, where $v_{\nu\nu}=\pm |p|g''(1)\ne0$.

For the stability assertion, normalize the mean of the weights to one.
If $a_j\to1$ in $C^{1,\alpha}$, min--max and compactness give subsequential
convergence of normalized first positive modes to nonzero modes of the
ball. To obtain convergence in $C^2(\overline B)$, we use the equation
$-\Delta v_j=\lambda_jv_j+\nabla\log a_j\cdot\nabla v_j$ with homogeneous
Neumann data. We obtain uniform $W^{2,p}$ bounds by starting at $p=2$ and
iterating Sobolev embedding to some $p>k$. The boundary Schauder
estimate then gives uniform $C^{2,\beta}$ bounds for some $\beta>0$
\cite{GT,Lieberman}. Boundary violations of \eqref{normcond} would
pass to the limit. For a sequence of interior critical points converging
to the boundary, integrate the normal derivative from the nearest
boundary point as in the proof of Theorem~\ref{thm:transfer} to obtain
the same contradiction. Interior limits contradict \eqref{intcond}.
Thus every nonzero member of the weighted first positive eigenspace
satisfies both hypotheses of Theorem~\ref{thm:transfer} for all
weights in the stated neighborhood. Applying that theorem for each
fixed geometry gives the assertion with $d=\dim E_*$.
The gap above this eigenspace ensures $V_1(G_\eps)\subseteq S_\eps$
for small $\eps$ by Lemma~\ref{lem:spec}.
\end{proof}

\begin{example}[A layer in three dimensions]
For the unit disk $B$, take $F=(-1,1)$ and $T_x(y)=y+h(x)$ with any
$h\in C^\infty_c(B)$. The domains
\[
 \big\{(x,z): |x|<1,\ \eps(h(x)-1)<z<\eps(h(x)+1)\big\}
\]
have constant vertical thickness and a possibly asymmetric middle
surface. Here $a\equiv2$, so Corollary~\ref{cor:ball} applies to
the full span of the first two positive modes, even if their
eigenvalues on $G_\eps$ differ.

For $T_x(y)=(1+\eta(x))y+h(x)$ with $\eta\in C_c^\infty(B)$ small
in $C^{1,\alpha}$, the weight is $a=2(1+\eta)$. For each such
deformation, \eqref{nc} and \eqref{sh} hold for the first positive
eigenspace of $G_\eps$ when $\eps$ is sufficiently small. The
limiting first positive eigenvalue can now be simple.

To see the splitting, write $\lambda=\mu_1(B)$ and normalize
$v_1=g(r)\cos\varphi$, $v_2=g(r)\sin\varphi$ in $L^2(B)$.
Since $g'(1)=0$ and $g(1)>0$, the function
\[
 A(r)=g'(r)^2-(r^{-2}+\lambda)g(r)^2
\]
is negative on an interval $(r_0,1)$ with $0<r_0<1$.
Take $0\le\chi\in C_c^\infty((r_0,1))$, $\chi\not\equiv0$, and
set $\eta=t b$ with $b=\chi(r)\cos(2\varphi)$. The weight is even
in each coordinate. Restrict the weighted problem to functions odd
in $x_1$ and even in $x_2$, and then to functions of the opposite
parities. Both the mass and energy forms are orthogonal across
different parity classes, so each restricted eigenfunction solves
the full equation. At $t=0$ the eigenvalue $\lambda$ is simple in each
subspace. The implicit function theorem for the normalized weak
equation gives differentiable branches $\lambda^{(i)}(t)$ issuing
from $v_i$. Indeed, in each subspace the shifted form is invertible
on the orthogonal complement of $v_i$ by the spectral gap.

Cancel the constant factor $2$ in the weight. Differentiating the
weak equation at zero and testing with $v_i$ cancels the derivative
of the eigenfunction and yields
\[
 (\lambda^{(i)})'(0)=\int_B b\big(|\nabla v_i|^2-\lambda v_i^2\big)\dd x .
\]
The difference of the two expressions in parentheses is
$A(r)\cos(2\varphi)$. Hence
\[
 (\lambda^{(1)})'(0)-(\lambda^{(2)})'(0)
 =\int_0^{2\pi}\cos^2(2\varphi)\dd\varphi
      \int_{r_0}^1\chi(r)A(r)r\dd r<0 .
\]
By min--max the two branches remain the first two positive
eigenvalues for small $|t|$, since their common value at zero is
isolated from the rest of the spectrum. They are distinct for all
sufficiently small $t\ne0$, so $d=1$ in this example.
\end{example}

\subsection{Full-dimensional perturbations of the ball}
The same second normal derivative test has an application with no
thin direction. We include an estimate on the entire group of
eigenvalues issuing from the first positive eigenvalue of the ball.

\begin{theorem}[A neighborhood of the ball]\label{thm:ball}
Fix $n\ge2$ and $0<\alpha<1$. Write $B_1$ for the unit ball in
$\R^n$. There are $\delta,c>0$ such that if a $C^{2,\alpha}$
diffeomorphism $\Phi$ of $\overline B_1$ onto its image satisfies
$\|\Phi-I\|_{C^{2,\alpha}(\overline B_1)}<\delta$ and $G=\Phi(B_1)$,
then the first $n$ positive Neumann eigenvalues, counted with
multiplicity, are separated from the next one. Let $S(G)$ be the
span of their eigenfunctions. For every $u\in S(G)$,
\[
 |\nabla u(X)|\ge c\,\|u\|_{L^2(G)}\,\dist(X,\partial G)\qquad(X\in G).
\]
Every nonzero such $u$ has precisely two critical points on
$\overline G$, its unique maximum and its unique minimum, both on
$\partial G$. In particular this holds for every $0\ne u\in V_1(G)$.
\end{theorem}
\begin{proof}
Suppose $\Phi_j\to I$ in $C^{2,\alpha}$ and put $G_j=\Phi_j(B_1)$.
By Lemma~\ref{lem:continuity} and the ball computation in
Corollary~\ref{cor:ball}, the first $n$ positive eigenvalues converge
to $\mu_1(B_1)$ and the next has a strictly larger limit.
Lemma~\ref{lem:smoothcompact} gives subsequential $C^2$ convergence
of the pullbacks of an orthonormal eigenbasis of this group to an
orthonormal basis of $V_1(B_1)$. The coefficient unit sphere is compact.
Hence, for any normalized $u_j\in S(G_j)$, a subsequence satisfies
$u_j\circ\Phi_j\to v$ in $C^2$ with $0\ne v\in V_1(B_1)$. The
corresponding physical gradients and Hessians at $\Phi_j(X)$ converge
uniformly to those of $v$ at $X$.

If the asserted gradient bound failed, a sequence of normalized
functions would have points $X_j\in G_j$ where the quotient by the
boundary distance tends to zero. Their limit, up to a subsequence,
is a critical point of $v$ and hence lies on $\partial B_1$.
At a nearest point $P_j\in\partial G_j$, write
$X_j=P_j-d_j\nu_j$ with $d_j=|X_j-P_j|$. The open segment lies
in $G_j$. The Neumann condition holds for every linear combination.
As in Corollary~\ref{cor:stable} and Section~\ref{sec:reg}, integration
along the segment shows that
$\nu_j\cdot\nabla u_j(X_j)/d_j$ tends to the negative of the nonzero
second normal derivative of $v$ at the limiting point. This contradicts
the choice of $X_j$.

On the sphere the limiting trace $g(1)p\cdot\theta$ has exactly two
critical points. Its tangential Hessian is negative definite at one
and positive definite at the other. In small convex coordinate balls
about these points the coordinate Hessians retain those signs,
uniformly for the converging traces. There is at most one critical
point in each such ball, and away from them the tangential gradients
are bounded away from zero. Compactness gives a maximum and a minimum,
so there is exactly one of each. Tangential criticality agrees with
full criticality on the physical boundary by the Neumann condition.
The sequential argument gives common constants for all sufficiently
small perturbations.
\end{proof}

\subsection{Coordinates from the first group of modes}
Li \cite[Corollary~1.2]{Li} obtained global coordinates on simply
connected planar H\"older domains when the first positive eigenspace
has dimension two. Near a ball the whole group of modes defines
coordinates even if the eigenvalues split. For thin layers the
analogous statement holds on each slice of the base.

\begin{corollary}\label{cor:coordinates}
In either of the following settings define a map $W$ on $\overline D$
with values in $\R^l$.
\begin{enumerate}
\item Under Theorem~\ref{thm:ball}, take $l=n$, $D=G$ and
$W=(u_1,\dots,u_l)$ for any $L^2(G)$-orthonormal basis of $S(G)$.
\item Under Corollary~\ref{cor:ball} with constant $a$, take
$l=k$, $D=B$ and an orthonormal basis $(u_1,\dots,u_l)$ of
$S_\eps$ for the scaled inner product. For fixed $y\in\overline F$
put
\[
 W(x)=(u_1,\dots,u_l)(\Psi_\eps(x,y)).
\]
\end{enumerate}
For sufficiently small perturbations or thickness, $W$ maps $D$
diffeomorphically onto a bounded strictly convex domain containing
zero and extends to a homeomorphism of closures. Moreover
\begin{equation}\label{eq:det}
 c\,\dist(X,\partial D)\le |\det DW(X)|\le C\,\dist(X,\partial D),
 \qquad X\in D .
\end{equation}
The constants are independent of the basis, and in the second case
also independent of $y$ and small $\eps$.
\end{corollary}
\begin{proof}
In the first case use the parametrization $\Phi$ of the ball, and
in the second case use the identity. Along any sequence tending to
the reference geometry the parametrized maps admit a subsequence
converging in $C^2$ to
\[
 W_0(r\theta)=c_0 g(r)Q\theta,\qquad c_0>0,\quad Q\in O(l),
\]
where $g$ is the ball profile in dimension $l$. For the first case
this follows from the proof of Theorem~\ref{thm:ball}. In the second
case \eqref{eq:approx} gives uniform convergence to the projected
maps up to second order, even for varying $y$. The projections have
Gram matrices converging to the identity in $L^2(B,a\dd x)$ by
\eqref{eq:approx} and $J_\eps\to J$. They lie in a fixed
$l$-dimensional space, which proves the subsequential assertion.

In both cases $W$ is smooth in $D$. For the layer this includes a
fixed $y\in\partial F$. Indeed, for any integer $m\ge2$ use
\eqref{eq:fluct} at an order greater than $m+k/2$ and repeat the
rescaling and reflection with all $|\alpha|\le m$.
Lemma~\ref{lem:decay} applies to this finite family, giving continuous
base derivatives through order $m$ on $K\times\overline F$ for each
$K\Subset B$. Integrating along base segments and taking limits from
$y\in F$ identifies these derivatives on the boundary slices as well.

The gradient estimates applied to all unit linear combinations give
$\min_{|p|=1}|DW(X)^Tp|\ge c\,\dist(X,\partial D)$.
The largest $l-1$ singular values of $DW$ have uniform positive lower
bounds by the $C^1$ convergence, since $g(r)/r$ extends to a strictly
positive function on $[0,1]$. All singular values are bounded above.
For a nearest boundary point $P$, we have $DW(P)\nu(P)=0$. The
uniform $C^2$ bound along $[P,X]$ bounds the smallest singular value
by $C|X-P|$. Taking the product proves \eqref{eq:det}.

The boundary map is an immersion by the same convergence. The
restriction of every unit linear combination $p\cdot W$ to the
boundary has exactly two critical points, one maximum and one minimum.
Indeed, if this failed, take a sequence with $p_j\to p$ and use
$C^2$ convergence to a height function on the sphere, as in
Theorem~\ref{thm:ball}. Write $H$ for the closed convex hull of the
boundary image. The support function
$\max_{\partial D}p\cdot W$ is uniformly positive on the unit sphere
by convergence to $W_0$, so $0\in\operatorname{int}H$.
Every supporting hyperplane meets $H$ at a single point because its
linear functional has a unique maximizing boundary point. Thus $H$
is strictly convex and $\partial H\subset W(\partial D)$.
Conversely, a normal to the immersed boundary image at $W(P)$ makes
$P$ a critical point of the associated height function and hence
one of its two extrema. This gives $W(\partial D)=\partial H$ and
injectivity on the boundary by uniqueness of the extrema.

Every height function has nonvanishing gradient in $D$. It follows
that $W(D)\subset\operatorname{int}H$. The local diffeomorphism
$W:D\to\operatorname{int}H$ is proper by compactness of $\overline D$
and the boundary identity. Its image is both open and closed in the
interior. A proper surjective local diffeomorphism is a covering map.
Since $D$ is connected and $\operatorname{int}H$ is convex, the
covering has one sheet. Compactness gives the conclusion on closures.
\end{proof}

\section{Products and transverse deformations}\label{sec:prod}

A direct product of the planar domain in Theorem~\ref{thm:neg}\textup{(i)}
with a short interval illustrates the role of the transverse profile.
The lifted eigenfunction is constant along the interval, so every
maximizing fiber reaches the boundary. In the closed tube it is the
term of order $\eps^4$ in \eqref{eq:profile} that selects a unique
point inside the fiber. More generally a product gives an exact way
to pass from a planar first mode to higher dimensions. We first treat
products with no interior critical points, then compute how a transverse
deformation separates the interior and boundary maxima when one factor
has an interior maximum.

\begin{theorem}[Products of planar domains and intervals]\label{thm:prod}
Let $G=G_1\times\cdots\times G_r$, where each factor is a bounded
interval or a bounded simply connected planar Lipschitz domain. Then
\eqref{nc} and \eqref{sh} hold for the full first positive eigenspace,
with no restriction on the relative sizes of the factors. In particular
this holds for every prism $D\times(0,L)$ over a simple polygon $D$.
The same conclusion holds if any planar factors are replaced by
bounded Jordan domains whose Riemann maps $\Phi$ from the unit disk
satisfy $\Phi'\in L^{2p}$ for some $p>1$.
\end{theorem}

\subsection{An exact rule for the full first eigenspace}
Let $G=\prod_{i=1}^r G_i$ be a finite product. Assume each bounded connected factor admits a compact embedding
$H^1(G_i)\hookrightarrow L^2(G_i)$ and has continuous first positive
eigenfunctions up to its boundary. Put $\mu_i=\mu_1(G_i)$,
$\mu_*=\min_i\mu_i$ and $I=\{i:\mu_i=\mu_*\}$.
Then
\begin{equation}\label{product}
 \mu_1(G)=\mu_*,\qquad V_1(G)=
 \left\{\sum_{i\in I}v_i(x_i):v_i\in V_1(G_i)\right\}.
\end{equation}
Indeed, take orthonormal Neumann eigenbases in the factors, starting
with the normalized constants. Their tensor products form an orthonormal
basis of $L^2(G)$ by Fubini. Testing on almost every slice and summing
the weak equations shows that each product is an eigenfunction with
eigenvalue the sum of its factor eigenvalues. The products lie in $H^1$
by the same slicing formula. Only finitely many sums lie below a fixed
bound, so this diagonalization also proves compactness on the product.
Only one factor can contribute a positive eigenvalue to a sum equal
to $\mu_*$. This proves \eqref{product}.

For $u$ in \eqref{product},
\begin{equation}\label{orth}
 |\nabla u|^2=\sum_{i\in I}|\nabla v_i(x_i)|^2.
\end{equation}
Thus \eqref{nc} holds on $G$ if and only if it holds on every
factor indexed by $I$. Necessity follows by lifting a single mode. The same equivalence
holds for \eqref{sh}, since a maximum of the sum requires a maximum in
every nonconstant summand, and likewise for minima.

\begin{proof}[Proof of Theorem~\ref{thm:prod}]
On an interval $(0,L)$ the first positive eigenfunctions are multiples
of $\cos(\pi t/L)$. For Lipschitz planar factors use \cite{DJYZ}. For the additional Jordan factors use
\cite[Theorem~1.1 and Proposition~2.1]{Li}. In particular if $\mu_1(D)=\pi^2/L^2$, every first mode on
the prism has the form
\[
 u(x,t)=v(x)+a\cos(\pi t/L),\qquad
 |\nabla u|^2=|\nabla v|^2+a^2(\pi/L)^2\sin^2(\pi t/L).
\]
The argument applies without change to the non-Lipschitz Jordan factors
because the input includes compactness and continuity.
\end{proof}

\subsection{Choosing a transverse frequency}
Here $d$ denotes the dimension of a factor. Let $D\subset\R^d$ be bounded, Lipschitz and star-shaped about $0$.
Assume $\mu=\mu_1(D)$ is simple and that its normalized eigenfunction
$u$ has a unique maximum on $\overline D$ at $0$, with
$\int_D u^2=1$. Write $A=-\Delta_D^N$,
and set $f(x)=x\cdot\nabla u(x)$. For $\tau>4\mu$ put
\begin{equation}\label{eq:wres}
 w_\tau=(A-\mu+\tau)^{-1}(2\mu u+\tau f).
\end{equation}
\begin{lemma}\label{lem:freq}
There is a $\tau>4\mu$ with $w_\tau(0)\ne0$.
\end{lemma}
\begin{proof}
Let $P_u$ be the orthogonal projection onto $\R u$. The identity
\[
 w_\tau=\frac{2\mu}{\tau}u+P_u f+
 \tau(A-\mu+\tau)^{-1}_{u^\perp}(I-P_u)f
\]
extends the family meromorphically past the interval $(0,\infty)$,
with a possible pole at $\mu$ from the constant mode. In particular
the last resolvent is regular at zero. Evaluation at $0$ is justified
as follows. Off the poles the resolvent is analytic in $L^2$. On
successively smaller interior balls, the equation and interior elliptic
estimates upgrade its local analyticity to $H^s$ for every fixed $s$,
since $u$ and $f$ are smooth there. Equivalently, one can apply the
estimates to the local power series using the resolvent identity.
Taking $s>d/2$ gives scalar meromorphic continuation and
\[
 \lim_{\tau\to0}\tau w_\tau(0)=2\mu u(0)>0.
\]
The identity theorem rules out vanishing on the entire interval
$(4\mu,\infty)$.
\end{proof}

\subsection{A perturbation in all additional dimensions at once}

\begin{proposition}\label{prop:lift}
Under the assumptions on $D$ above, take $m\ge1$ and any $\tau>4\mu$
with $w_\tau(0)\ne0$. Set $a=\pi/\sqrt{\tau}$, $Q=(-a,a)^m$ and
\[
 H(z)=\sum_{j=1}^m\cos(\pi z_j/a),\quad
 b_\delta(z)=1+\delta H(z),\quad
 G_\delta=\{(b_\delta(z)x,z):x\in D,\ z\in Q\}.
\]
For small $|\delta|$ the domain is star-shaped and its first positive
eigenvalue is simple. Normalize the first positive eigenfunction
$u_\delta$ by $\int_{G_\delta}u_\delta^2=|Q|$.
For $U_\delta(x,z)=u_\delta(b_\delta(z)x,z)$ choose the sign by
\[
 \int_{D\times Q} U_\delta(x,z)u(x)\dd x\dd z>0 .
\] As $\delta\to0$
through the sign for which $\delta w_\tau(0)>0$,
\begin{equation}\label{eq:splitting}
 \max_{\overline G_\delta} u_\delta-\max_{\partial G_\delta}u_\delta
 =2|\delta|\,|w_\tau(0)|+o(|\delta|).
\end{equation}
\end{proposition}
\begin{proof}
Let $P=D\times Q$ and $F_\delta(x,z)=(b_\delta(z)x,z)$.
Then $-\Delta H=\tau H$, $\partial_\nu H=0$ on the faces,
$\int_QH=0$, $H(0)=m$, and $H\le m-2$ on $\partial Q$.
Since $\mu_1(Q)=\tau/4>\mu$, the first positive mode on $P$ is
$u(x)$ and is simple. The maps $F_\delta$ are bi-Lipschitz for small
$|\delta|$. Their images are star-shaped for either sign of $\delta$.
Indeed $b_\delta(z)-z\cdot\nabla b_\delta(z)>0$ for small $|\delta|$.
Thus $r/b_\delta(rz)$ is increasing for $0\le r\le1$ and
\[
 F_\delta^{-1}(rF_\delta(x,z))
 =\left(\frac{r b_\delta(z)}{b_\delta(rz)}x,rz\right)\in P.
\]

In the fixed coordinates the normalization reads
$\int_P b_\delta^d U_\delta^2=|Q|$, and the sign condition gives
$U_0(x,z)=u(x)$. With $b=b_\delta$, the pulled-back
mass is $\int_P b^d U\psi$ and the energy is
\begin{align}
 a_\delta(U,\psi)
 &=\int_P b^{d-2}\nabla_xU\cdot\nabla_x\psi
      +\int_P b^d L_b U\cdot L_b\psi,\label{eq:scaling}\\
 L_b U&=\nabla_z U-b^{-1}\nabla_z b\,(x\cdot\nabla_x U).\notag
\end{align}
These forms depend analytically on $\delta$. The implicit function
theorem gives an analytic branch in $H^1(P)\times\R$. At zero the
linearized weak operator is invertible on the orthogonal complement of
the simple mode by the spectral gap, the scalar eigenvalue variation
covers the missing direction, and the normalization fixes the component
along $u$. By Lemma~\ref{lem:continuity} the first positive eigenvalue remains
simple and separated from the rest of the spectrum. The analytic
branch through $u$ has $\int_P U_\delta u\to\int_Pu^2=|Q|>0$,
so it is exactly the normalized branch selected above.

A dot denotes differentiation at zero. Testing the differentiated
equation against $u$ yields $\dot\mu=0$ since $\int_Q H=0$.
The normalization gives $\int_P\dot Uu=0$. For arbitrary $\psi\in H^1(P)$,
\begin{align*}
 \int_P(\nabla\dot U\cdot\nabla\psi-\mu\dot U\psi)
 &=d\mu\int_P H u\psi-(d-2)\int_P H\nabla_x u\cdot\nabla_x\psi
       +\int_P f\nabla_zH\cdot\nabla_z\psi\\
 &=\int_P H(2\mu u+\tau f)\psi.
\end{align*}
Here the first reduction uses the eigenfunction equation on $D$ and the
second uses the Neumann equation for $H$ on $Q$. Uniqueness on $u^\perp$
now gives
\begin{equation}\label{eq:dotU}
 \dot U(x,z)=H(z)w_\tau(x).
\end{equation}

For any closed ball $K\Subset D$ centered at zero, the expansion
\begin{equation}\label{eq:Cexp}
 U_\delta(x,z)=u(x)+\delta H(z)w_\tau(x)+o(|\delta|)
\end{equation}
holds uniformly on $K\times\overline Q$. To see this, reflect the
equation evenly across every face in $z$. The cosine and $b_\delta$
extend smoothly by even reflection, and the mixed coefficients in
\eqref{eq:scaling} acquire exactly the reflection signs. On a larger
interior $x$-ball the reflected coefficients are smooth with all fixed
derivatives bounded uniformly. The equation for
$(U_\delta-u)/\delta$ has a uniformly smooth forcing obtained by applying
the coefficient difference quotients to $u$, and a bounded zeroth-order
term. Its $H^1$ bound and successive interior estimates give compactness
in $C^0$ on $K\times\overline Q$. The $H^1$ derivative identifies the
unique limit as \eqref{eq:dotU}.

As $\delta\to0$, every maximizer on $\overline P$ has $x\to0$,
by Lemma~\ref{lem:continuity} and the unique maximum of $u$. The same
holds for maximizers on $\partial P$, since $u(0)$ occurs on
$\{0\}\times\partial Q$ at $\delta=0$. In particular the latter
maximizers lie on $D\times\partial Q$ for small $|\delta|$.
In \eqref{eq:Cexp}, $u(x)\le u(0)$ and $w_\tau(x)=w_\tau(0)+o(1)$
at both kinds of maximizers. The upper bounds obtained this way
match the lower bounds from $x=0$ and a maximizing $z$ for $H$ on
the corresponding set. Since $\max_{\overline Q}H=m$ and
$\max_{\partial Q}H=m-2$, we get
\begin{align*}
 \max_{\overline P} U_\delta&=u(0)+m\delta w_\tau(0)+o(|\delta|),\\
 \max_{\partial P} U_\delta&=u(0)+(m-2)\delta w_\tau(0)+o(|\delta|).
\end{align*}
Subtraction proves \eqref{eq:splitting}.
\end{proof}

In particular, one may take the three-dimensional domain of
Atar and Burdzy \cite{AB} as the initial factor. The scalar
meromorphic function in Lemma~\ref{lem:freq} has only isolated zeros
in $(4\mu,\infty)$, so arbitrarily short transverse sides are possible.
For a fixed admissible side length this produces examples arbitrarily
close to the direct product.

\appendix
\section{The boundary multiplier on a sphere}\label{app:kernel}
The planar proofs of \cite{OAI} use a squared Hilbert distance
$D_p(s,t)=K(p,s)K(p,t)/N(s,t)$ on the boundary. Even on the ball the
same prescription is impossible in dimension at least three.

\begin{proposition}\label{prop:obstruction}
Let $B$ be the unit ball of $\R^n$, $n\ge3$, and let
$0\le\lambda<\lambda_1^D(B)$. Write $K_\lambda$ for the Dirichlet
Poisson kernel of $-\Delta-\lambda$ and
$N_\lambda(s,t)=-\partial_{\nu_s}K_\lambda(s,t)$ for $s\ne t$.
For fixed $p\in B$ there is no map $b:\partial B\to\mathcal H$ into
a real Hilbert space satisfying
\[
 \|b(s)-b(t)\|^2=K_\lambda(p,s)K_\lambda(p,t)/N_\lambda(s,t)
 \quad(s\ne t).
\]
\end{proposition}
\begin{proof}
With $\sigma_{n-1}=|\mathbb S^{n-1}|$ one has
\[
 K_0(x,t)=\frac{1-|x|^2}{\sigma_{n-1}|x-t|^n},
 \qquad N_0(s,t)=\frac{2}{\sigma_{n-1}|s-t|^n}.
\]
For nonnegative smooth boundary data, the solution for $\lambda$ dominates
the harmonic solution by the maximum principle below the first Dirichlet
eigenvalue. Thus $K_\lambda\ge K_0$. Both kernels vanish at $s\ne t$,
so the inward difference quotient gives $N_\lambda\ge N_0$ off the
diagonal. Since $K_\lambda(p,\cdot)$ is bounded and strictly positive,
the asserted identity implies
$\|b(s)-b(t)\|\le C_p|s-t|^{n/2}$. Subdivide a great-circle arc
of length $\ell$ into $m$ equal parts. The triangle inequality gives
\[
 \|b(s)-b(t)\|\le C_p\ell^{n/2}m^{1-n/2}\longrightarrow0.
\]
This contradicts the strict positivity of the ratio at distinct points.
\end{proof}

\pdfbookmark[1]{Declarations}{decls}
\section*{Declarations}

\subsection*{ Competing interests}
There are no competing interests.

\subsection*{ Funding }
The research of Dai was supported by the National Natural
Science Foundation of China (No. 12371110). The research of Zhang was
supported by National Natural Science Foundation of China (No. 12301133) and the Postdoctoral Science
Foundation of China (No. 2024T170353).

\subsection*{Data availability}
Not applicable.

\subsection*{Use of AI tools}
ChatGPT (OpenAI) was used to assist with the development of the
arguments, mathematical calculations, drafting and revision of the
manuscript, literature checks, figure preparation and typesetting.
The authors take responsibility for the content of the manuscript.

\pdfbookmark[1]{References}{refs}

\end{document}